\documentclass{amsart}

\usepackage{lipsum}
\usepackage{amsfonts}
\usepackage{graphicx}
\usepackage{amsmath}
\usepackage{amssymb}
\usepackage[english]{babel}
\usepackage{tikz-cd}
\usepackage{hyperref}
\usepackage{tikz}
\usepackage{tikz-cd}
\usepackage{enumitem}
\usepackage{csquotes}

\newtheorem{theorem}{Theorem}[section]
\newtheorem{lemma}{Lemma}[section]
\newtheorem{proposition}{Proposition}[section]
\newtheorem{corollary}{Corollary}[section]
\newtheorem{definition}{Definition}[section]
\newtheorem{observation}{Observation}[section]
\newtheorem{notation}{Notation}[section]
\newtheorem{example}{Example}[section]
\newcommand{\Hom}{\operatorname{Hom}}

\begin{document}
\sloppy
\title{Projective Supermodules over Quadratic Superalgebras}

\author{Frank Murphy-Hernandez}
\address{Facultad de Ciencias, UNAM, Mexico City}
\email{murphy@ciencias.unam.mx}

\author{José Lopez-Alvarado}
\address{Centro de Ciencias Matem\'aticas, UNAM, Mexico City}
\email{josejuan18@ciencias.unam.mx}


\date{\today}

\begin{abstract}
We study projective supermodules over unital superalgebras, focusing on quadratic superalgebras $A_f=R[u]/(u^2-f)$, where $R$ is a commutative semilocal ring and $u$ is odd. We characterize when every projective
supermodule is superfree: this holds precisely when $\operatorname{Spec}(R)$ is connected and $V(f)$ is empty or connected. When $\operatorname{Spec}(R)$ is connected and $f$ is not a unit, we classify projective supermodules of arbitrary rank by their residual even and odd ranks on the connected components of $V(f)$. Every admissible family of cardinal ranks is realized by direct sums of explicitly constructed rank-one projectives. If $V(f)$ has $s$ connected components, there are exactly $2^s$ indecomposable projective classes and $(r+1)^s$ projective classes of each finite rank $r$, up to even isomorphism, where rank is measured
over $R$ on the even component. We describe all additive relations among the rank-one classes and show that cancellation holds for finitely generated projectives, although uniqueness of decomposition into indecomposables fails when $s\geq 2$.
\end{abstract}

\maketitle

\section*{Introduction}

Superalgebras and supermodules provide an algebraic framework for studying structures equipped with a $\mathbb{Z}_2$-grading. They arise naturally in representation theory, supergeometry, and the mathematical
formulation of supersymmetry \cite{manin1988gauge,varadarajan2004supersymmetry}. Within this framework, projective supermodules play a basic role in homological constructions and algebraic $K$-theory \cite{jaber2009algebraic,morye2023notes}. Their study involves both familiar questions from ordinary module theory and additional questions concerning the parity of generators and the existence of homogeneous bases.

Throughout this paper, morphisms of supermodules preserve parity. A supermodule over a unital superalgebra $A=A_0\oplus A_1$ is called \emph{superfree} if it admits a homogeneous basis, or equivalently, if it is isomorphic to
\[
A^{(I)}\oplus(\Pi A)^{(J)}
\]
for suitable sets $I$ and $J$, where $\Pi$ denotes the parity-shift functor. Projective supermodules are precisely the graded direct summands of superfree modules. This characterization leads to two questions: under what conditions is every projective supermodule superfree, and how can projective supermodules be classified when homogeneous bases do not always exist?

The graded local case provides a natural starting point. Graded locality must be distinguished from locality of the underlying ring: a superalgebra may have a unique maximal graded left ideal while possessing several ordinary maximal left ideals. We describe maximal graded left ideals in terms of maximal left ideals of the even part and obtain a corresponding description of the graded Jacobson radical. These results identify graded locality with locality of $A_0$ and lead to a graded version of Kaplansky's theorem: every projective supermodule over a graded local superalgebra is superfree, without a finite generation hypothesis.

Our main results concern the quadratic superalgebras
\[
A_f=R[u]/(u^2-f),\qquad |u|=1,
\]
where $R$ is a commutative, unital, nonzero semilocal ring and $f\in R$. Here $u$ commutes with $R$, so that $(A_f)_0=R$ and $(A_f)_1=Ru$. These superalgebras need not be supercommutative. We prove that every projective $A_f$-supermodule is superfree if and only if $\operatorname{Spec}(R)$ is connected and
\[
V(f)=\operatorname{Spec}(R/(f))
\]
is either empty or connected. Moreover, for this family, requiring only finitely generated projective supermodules to be superfree gives the same criterion. Thus projective-freeness extends beyond the graded local case and depends on both the topology of the even spectrum and the closed subset defined by the square of the odd generator.

When $\operatorname{Spec}(R)$ is connected and $f$ is not a unit, we obtain a classification even when $V(f)$ is disconnected. Let $C_1,\dots,C_s$ be its connected components. For a projective supermodule $P$, reduction modulo $u$ determines an even rank $\kappa_i$ and an odd rank $\lambda_i$ on each $C_i$. These cardinals satisfy
\[
\kappa_i+\lambda_i=r,
\]
where $r=\operatorname{rk}_R P_0$ is independent of $i$. We prove that these residual parity ranks determine $P$ up to even isomorphism and that every family satisfying these equalities is realized. The construction uses explicit even idempotents on $A_f\oplus\Pi A_f$ and realizes arbitrary projectives as direct sums of rank-one projectives.

Several consequences follow from this classification. There are exactly $2^s$ even isomorphism classes of nonzero indecomposable projectives and $(r+1)^s$ classes of projectives of each finite rank $r$, of which $r+1$ are superfree. A projective supermodule is superfree precisely when its residual parity pair is constant across the components of $V(f)$. We also describe all additive relations among the rank-one classes. These relations show that cancellation holds for finitely generated projectives, whereas uniqueness of decomposition into indecomposables fails when $s\geq 2$. 

The arguments combine graded module theory with classical results on projective modules over ordinary rings. In particular, the treatment of arbitrary ranks uses the results of Hinohara \cite{hinohara1962projective,hinohara1963weakly} and Příhoda \cite{prihoda2007projective}, together with a Morita equivalence associated with the projective generator $A\oplus\Pi A$. The classification distinguishes even isomorphism classes throughout; in particular, a projective supermodule is not identified with its parity shift in advance. 

The paper begins with the construction of free supermodules and the standard characterizations of projectivity, including a dual basis criterion. We then study maximal graded left ideals, graded radicals, and graded local superalgebras. After establishing the graded Kaplansky theorem, we investigate projective-freeness beyond locality and prove the connectivity criterion for quadratic superalgebras. The final section gives the classification by residual parity ranks, explicit representatives, and the resulting decomposition relations.

\section{Preliminaries}
\label{sec:preliminaries}

Let $K$ be a field of characteristic zero. A \emph{super $K$-vector space} is a $K$-vector space $V$ equipped with a decomposition $V=V_0\oplus V_1$. We call an element of $(V_0\cup V_1)\setminus\{0\}$ a homogeneous element of $V$. We have a function $\lvert \cdot \rvert\colon (V_0\cup V_1)\setminus\{0\}\to \mathbb{Z}_2$ given by
\[
\lvert v\rvert =
\begin{cases}
0, & \text{if } v\in V_0,\\
1, & \text{if } v\in V_1.
\end{cases}
\]
This function is called the \emph{degree} or \emph{parity}. 

A morphism of super $K$-vector spaces is a $K$-linear transformation $f\colon V\to W$ such that $f(V_i)\subseteq W_i$ for $i=0,1$. Thus we obtain the category of super $K$-vector spaces, denoted by $s\mathcal{V}_K$. We denote the set of morphisms from $V$ to $W$ by $s\Hom_K(V,W)$. This category is monoidal with tensor product given by
\[
(V\otimes W)_0 = (V_0\otimes W_0)\oplus (V_1\otimes W_1),\qquad
(V\otimes W)_1 = (V_0\otimes W_1)\oplus (V_1\otimes W_0).
\]
Moreover, $s\mathcal{V}_K$ has a symmetry $\tau$ defined on homogeneous elements by
\[
\tau_{V,W}(v\otimes w)=(-1)^{\lvert v\rvert\lvert w\rvert}\, w\otimes v,
\]
and extended linearly.

\medskip

A \emph{super $K$-algebra} is a super vector space $A$ equipped with two super morphisms $\mu\colon A\otimes A\to A$ and $\eta\colon K\to A$ that make the following diagrams commute:
\[
\begin{tikzcd}
A\otimes A\otimes A \arrow[d, "\mu\otimes 1_A"'] \arrow[r, "1_A\otimes\mu"] & A\otimes A \arrow[d, "\mu"] \\
A\otimes A \arrow[r, "\mu"'] & A
\end{tikzcd}
\qquad
\begin{tikzcd}
K\otimes A \arrow[rd, "="'] \arrow[r, "\eta\otimes 1_A"] & A\otimes A \arrow[d, "\mu"] & A\otimes K \arrow[l, "1_A\otimes\eta"'] \arrow[ld, "="] \\
& A &
\end{tikzcd}
\]
We shall often denote a super $K$-algebra $(A,\mu,\eta)$ simply by $A$ when the structure maps are clear from the context.

\begin{example}\label{ex:superalgebras}
\begin{enumerate}[leftmargin=*]
\item For any super $K$-vector space $V$, the space of $K$-linear maps
\[
 End_K(V) :=  Hom_K(V,V)
\]
becomes a super $K$-algebra with grading
\[
 End_K(V)_i := \{ f \in  End_K(V) \mid f(V_j)\subseteq V_{i+j}\text{ for }j=0,1\}.
\]

\item Let $V$ be a $K$-vector space. The tensor algebra $T(V)$ is a super $K$-algebra with grading
\[
\bigl(T(V)\bigr)_i := \bigoplus_{k\ge 0} V^{\otimes (2k+i)}.
\]

\item The exterior algebra $\bigwedge V$ is a super $K$-algebra with grading
\[
\bigl(\bigwedge V\bigr)_i := \bigoplus_{k\ge 0} \bigwedge^{2k+i} V.
\]
\end{enumerate}
\end{example}

A super $K$-algebra $A$ is called \emph{supercommutative} if $\mu\circ \tau = \mu$. Equivalently, for all homogeneous elements $a,b\in A$,
\[
ab = (-1)^{\lvert a\rvert\lvert b\rvert} ba.
\]
We shall work with arbitrary super $K$-algebras, not necessarily supercommutative. When supercommutativity is required, we will state it explicitly.

\begin{example}
Let $V$ be a $K$-vector space and let $A$ be a commutative $K$-algebra.
\begin{enumerate}[leftmargin=*]
\item The exterior algebra $\bigwedge V$ is a supercommutative super $K$-algebra.
\item The tensor product $A\otimes \bigwedge V$ is a supercommutative super $K$-algebra.
\end{enumerate}
\end{example}

There exist super $K$-algebras whose underlying algebra is commutative but which are not supercommutative. For instance, consider the quotient
\[
A = K[t]/\langle t^2-1\rangle
\]
with grading $A_0 = \pi(K)$ and $A_1 = \pi(Kt)$, where $\pi\colon K[t]\to A$ is the canonical projection. As a $K$-algebra, $A$ is commutative, but it is not supercommutative because $\pi(t)^2 = \pi(1)\neq 0$, whereas supercommutativity would force $2\pi(t)^2=0$, which fails in characteristic zero.

\medskip

A \emph{super left $A$-module} is a super $K$-vector space $M=M_0\oplus M_1$ together with a super morphism $\rho\colon A\otimes M\to M$ making the following diagrams commute:
\[
\begin{tikzcd}
A\otimes A\otimes M \arrow[r, "1_A\otimes\rho"] \arrow[d, "\mu\otimes 1_M"'] & A\otimes M \arrow[d, "\rho"] \\
A\otimes M \arrow[r, "\rho"'] & M
\end{tikzcd}
\qquad
\begin{tikzcd}
K\otimes M \arrow[rr, "\eta\otimes 1_M"] \arrow[dr, "="'] & & A\otimes M \arrow[dl, "\rho"] \\
& M &
\end{tikzcd}.
\]
Equivalently, it is an $A$-module satisfying $A_i M_j \subseteq M_{i+j}$ for all $i,j\in\mathbb{Z}_2$. Super right $A$-modules are defined analogously.

A morphism of super left $A$-modules is a left $A$-module homomorphism $f\colon M\to N$ that preserves the grading, i.e., $f(M_i)\subseteq N_i$ for $i=0,1$. The resulting category is denoted by $s\mathcal{M}_A$, and the set of morphisms from $M$ to $N$ by $s\Hom_A(M,N)$. Similarly, we have the category of super right $A$-modules, denoted by $\mathcal{M}_{A}$ (or $s\mathcal{M}_{A}$ when the side is clear from context).

\begin{notation}\label{not:hom-parity}
In the literature on superalgebras it is common to write $\Hom_A(M,N)$ for the space of $A$-linear maps over the underlying algebra, without requiring them to preserve parity. This space carries a natural super vector space structure, and its even part consists precisely of the $A$-linear maps that preserve the grading. In this article, however, $s\Hom_A(M,N)$ always denotes the set of morphisms in the category of supermodules, i.e., the $A$-linear maps that preserve parity. Equivalently,
\[
s\Hom_A(M,N)=\{f\in \Hom_A(M,N) : f(M_i)\subseteq N_i \text{ for } i=0,1\},
\]
where on the right-hand side $\Hom_A(M,N)$ is interpreted as the ordinary $\Hom$ over the underlying algebra. When we need to consider all $A$-linear maps, without any parity restriction, we will say so explicitly and write $\underline{\Hom}_A(M,N)$.
\end{notation}

\medskip

A \emph{super $A$-bimodule} $M$ is a super left and right $A$-module such that the left and right actions commute, i.e., the diagram
\[
\begin{tikzcd}
A\otimes M\otimes A \arrow[r, "1_A\otimes \rho_r"] \arrow[d, "\rho_l\otimes 1_A"'] & A\otimes M \arrow[d, "\rho_l"] \\
M\otimes A \arrow[r, "\rho_r"'] & M
\end{tikzcd}
\]
commutes, where $\rho_l\colon A\otimes M\to M$ and $\rho_r\colon M\otimes A\to M$ are the left and right actions. Morphisms of super $A$-bimodules are morphisms that are both left and right $A$-linear. We denote the category of super $A$-bimodules by $s\mathcal{BM}_A$.

Let $A$ be a super $K$-algebra with $A_1\neq 0$. Every super left $A$-module is in particular a left $A$-module, but the converse is false. Indeed, consider the super vector space $\bar A$ whose even part is the underlying vector space of $A$ and whose odd part is zero; that is, $\bar A_0=A$ and $\bar A_1=0$. Then $\bar A$ is a left $A$-module via the usual multiplication, but it is not a super left $A$-module because for $a_1\in A_1$ and $x\in \bar A_0=A$, we have $a_1x\in A=\bar A_0$, whereas a super left module would require $a_1x\in \bar A_1=0$.

\medskip

We recall the notion of an abelian category, as it provides the right setting for homological algebra.

\begin{definition}\label{def:abelian}
A category $\mathcal{A}$ is \emph{abelian} if it is additive, has kernels and cokernels, and is normal and conormal. We refer to \cite{freyd1964abelian} for a comprehensive treatment.
\end{definition}

An object $A\in\mathcal{A}$ in an abelian category defines a functor $\Hom_{\mathcal{A}}(A,-)\colon \mathcal{A}\to \mathbf{Ab}$, which is left exact. The object $A$ is called \emph{projective} if this functor is exact. A standard reference for homological algebra is \cite{weibel1994introduction}.

\section{Free Super Modules}
\label{sec:free}

Although our ultimate goal is to study projective super modules, we first develop the theory of free super modules. As in the category of ordinary vector spaces, for every super $K$-algebra $A$ and each super left (or right) $A$-module $M$, the functor $s\Hom_A(M,-)$ is left exact. This follows once we know that the category $s\mathcal{M}_A$ is abelian. Indeed, we have the following standard result.

\begin{proposition}\label{prop:sMod_abelian}
Let $A$ be a super $K$-algebra. Then the category of super left (respectively, right) $A$-modules is abelian.
\end{proposition}

\begin{proof}
See \cite{dade1980group}.
\end{proof}

\begin{corollary}\label{cor:Hom_left_exact}
For any super left $A$-module $M$, the functor
\[
s\Hom_A(M,-)\colon s\mathcal{M}_A \longrightarrow \mathrm{Ab}
\]
is left exact.
\end{corollary}

\begin{proof}
This follows directly from the fact that $s\mathcal{M}_A$ is an abelian category.
\end{proof}

A super left $A$-module $P$ is called \emph{projective} if the functor $s\Hom_A(P,-)$ is exact. Since this functor is always left exact, this is equivalent to requiring that it be right exact. However, before characterising projectives, we focus on their building blocks: free super modules.

\medskip

To construct free super modules, we first need the notion of a super set.

\begin{definition}\label{def:superset}
A \emph{super set} $X$ is a set equipped with a decomposition $X=X_0\sqcup X_1$. There is a function $\lvert \cdot \rvert\colon X\to \mathbb{Z}_2$ given by
\[
\lvert x\rvert =
\begin{cases}
0, & \text{if } x\in X_0,\\
1, & \text{if } x\in X_1.
\end{cases}
\]
This function is called the \emph{degree} or \emph{parity}. A morphism of super sets is a map $f\colon X\to Y$ such that $f(X_i)\subseteq Y_i$ for $i=0,1$. The resulting category is denoted by $s\mathbf{Set}$, and the set of morphisms from $X$ to $Y$ by $s\Hom(X,Y)$.
\end{definition}

Now, every super left $A$-module $M=M_0\oplus M_1$ gives rise to a super set $\mathcal{R}(M):=M_0\sqcup M_1$. Furthermore, each morphism $f\colon M\to N$ of super left $A$-modules induces a morphism of super sets
\[
\mathcal{R}(f):= f_0\sqcup f_1 \colon M_0\sqcup M_1 \longrightarrow N_0\sqcup N_1,
\]
where $f_i = \iota_i^N f|_{M_i}$ and $\iota_i^N\colon N_i \hookrightarrow N_0\sqcup N_1$ is the inclusion. This defines a functor
\[
\mathcal{R}\colon s\mathcal{M}_A \longrightarrow s\mathbf{Set}.
\]

\begin{proposition}\label{prop:R_faithful}
The functor $\mathcal{R}$ is faithful.
\end{proposition}

\begin{proof}
If $f,g\colon M\to N$ are morphisms of super left $A$-modules such that $\mathcal{R}(f)=\mathcal{R}(g)$, then for every homogeneous $m\in M_i$ we have
\[
f(m)= (f_0\sqcup f_1)(m) = (g_0\sqcup g_1)(m) = g(m).
\]
Since every element of $M$ is a sum of homogeneous elements, it follows that $f=g$. Hence $\mathcal{R}$ is faithful.
\end{proof}

We now introduce the left adjoint of $\mathcal{R}$, which will yield the free modules.

\begin{definition}\label{def:F_functor}
For a super set $X$, define
\[
\mathcal{F}(X):= \left\{ f\colon X\to A \mid \lvert \operatorname{supp}(f)\rvert < \infty \right\},
\]
where $\operatorname{supp}(f)=\{x\in X : f(x)\neq 0\}$. This is a $K$-vector space under pointwise operations. Moreover, it becomes a super $K$-vector space with grading
\[
\bigl(\mathcal{F}(X)\bigr)_0 := \left\{ f\in \mathcal{F}(X) \mid f(X_i)\subseteq A_i \text{ for } i=0,1 \right\},
\]
\[
\bigl(\mathcal{F}(X)\bigr)_1 := \left\{ f\in \mathcal{F}(X) \mid f(X_i)\subseteq A_{i+1} \text{ for } i=0,1 \right\}.
\]
With pointwise left multiplication by elements of $A$, $\mathcal{F}(X)$ becomes a super left $A$-module.
\end{definition}

The following proposition verifies that this grading is well defined and gives the super module structure.

\begin{proposition}\label{prop:F_module}
For every super set $X$, $\mathcal{F}(X)$ is a super left $A$-module.
\end{proposition}

\begin{proof}
Let $f\in \mathcal{F}(X)$. For $i,j\in\{0,1\}$, define $f_{ij}\colon X_i\to A_j$ by $f_{ij}:=\pi_j^A f \iota_i^X$, where $\iota_i^X\colon X_i\hookrightarrow X_0\sqcup X_1$ and $\pi_j^A\colon A_0\oplus A_1\to A_j$ are the inclusion and projection, respectively. Define $f_0\colon X\to A_0\oplus A_1$ by
\[
f_0(x) =
\begin{cases}
f_{00}(x), & \text{if } x\in X_0,\\
f_{11}(x), & \text{if } x\in X_1,
\end{cases}
\]
and $f_1\colon X\to A_0\oplus A_1$ by
\[
f_1(x) =
\begin{cases}
f_{01}(x), & \text{if } x\in X_0,\\
f_{10}(x), & \text{if } x\in X_1.
\end{cases}
\]
Then $f=f_0+f_1$. Moreover, by construction $f_0\in (\mathcal{F}(X))_0$ and $f_1\in (\mathcal{F}(X))_1$. The intersection of the even and odd parts is trivial, so
\[
\mathcal{F}(X) = (\mathcal{F}(X))_0 \oplus (\mathcal{F}(X))_1.
\]
It remains to check the action. Let $a\in A_i$ and
$f\in(\mathcal F(X))_j$. For every $x\in X_k$, the
definition of the grading gives $f(x)\in A_{j+k}$.
Hence
\[
(af)(x)=af(x)\in A_{i+j+k}.
\]
Moreover, $\operatorname{supp}(af)\subseteq
\operatorname{supp}(f)$, so $af$ has finite support.
Therefore
\[
af\in(\mathcal F(X))_{i+j},
\]
and $\mathcal F(X)$ is a super left $A$-module.
\end{proof}

For each $x\in X$, define the delta function $\delta_x\colon X\to A$ by
\[
\delta_x(y)=
\begin{cases}
1_A, & y=x,\\
0, & y\neq x.
\end{cases}
\]
If $x\in X_i$, then $\delta_x\in (\mathcal{F}(X))_i$. Hence we obtain a canonical morphism of super sets
\[
\eta_X\colon X \longrightarrow \mathcal{R}(\mathcal{F}(X)),\qquad x\mapsto \delta_x,
\]
which is injective.

Every $f\in \mathcal{F}(X)$ can be written uniquely as a finite sum
\[
f = \sum_{x\in X} a_x \delta_x,
\]
with $a_x = f(x) \in A$. In general, the coefficients $a_x$ need not be homogeneous. However, $f$ is even (resp. odd) if and only if each $a_x$ is homogeneous of degree $\lvert x\rvert$ (resp. $\lvert x\rvert+1$) for all $x\in X$.

Now, for a morphism of super sets $\varphi\colon X\to Y$, we define
\[
\mathcal{F}(\varphi)\colon \mathcal{F}(X)\to \mathcal{F}(Y),\qquad
\sum a_x \delta_x \longmapsto \sum a_x \delta_{\varphi(x)}.
\]
This map is well defined because each element of
$\mathcal F(X)$ has finite support, and the image
of a finite set under $\varphi$ is finite. More precisely,
\[
\operatorname{supp}\bigl(\mathcal F(\varphi)(f)\bigr)
\subseteq
\varphi\bigl(\operatorname{supp}(f)\bigr).
\]
The map is $A$-linear and preserves parity, since
$\varphi$ preserves parity. Thus it is a morphism
of super left $A$-modules. Thus we have a functor
\[
\mathcal{F}\colon s\mathbf{Set} \longrightarrow s\mathcal{M}_A.
\]

We now establish the adjunction between $\mathcal{F}$ and $\mathcal{R}$.

\begin{proposition}\label{prop:adjunction}
The functor $\mathcal{F}$ is left adjoint to $\mathcal{R}$. Explicitly, for every super left $A$-module $M$ and every morphism of super sets $f\colon X\to \mathcal{R}(M)$, there exists a unique morphism of super left $A$-modules $\bar f\colon \mathcal{F}(X)\to M$ such that the diagram
\[
\begin{tikzcd}
X \arrow[r, "f"] \arrow[d, "\eta_X"'] & \mathcal{R}(M) \\
\mathcal{R}(\mathcal{F}(X)) \arrow[ru, "\mathcal{R}(\bar f)"'] &
\end{tikzcd}
\]
commutes.
\end{proposition}

\begin{proof}
Given $f\colon X\to \mathcal{R}(M)$, define $\bar f\colon \mathcal{F}(X)\to M$ on the basis elements by
\[
\bar f\left(\sum a_x \delta_x\right) := \sum a_x f(x).
\]
This is well defined and clearly $A$-linear. Since $f$ preserves parity, $\bar f$ preserves the super grading. The commutativity follows immediately from $\bar f(\delta_x)=f(x)$. Uniqueness follows from the faithfulness of $\mathcal{R}$ (or directly from the fact that the $\delta_x$ form an $A$-basis).
\end{proof}

With this adjunction at hand, we can define free super modules.

\begin{definition}\label{def:free}
A super left $A$-module $M$ is called \emph{super $A$-free} if it is isomorphic to $\mathcal{F}(X)$ for some super set $X$.
\end{definition}

To give a concrete description of free modules, we introduce the \emph{parity shift} (or mirror) functor.

\begin{definition}\label{def:Pi}
For a super left $A$-module $M=M_0\oplus M_1$, we define its parity shift $\Pi M$ by
\[
(\Pi M)_0 := M_1,\qquad (\Pi M)_1 := M_0,
\]
with the same left $A$-action. Thus $\Pi M$ is again a super left $A$-module.
\end{definition}

The following lemma shows that the free module on a one-point set is either $A$ or $\Pi A$.

\begin{lemma}\label{lem:one_point}
Let $X=\{\ast\}$ be a one-element set. There are two canonical ways to make $X$ into a super set: either $X_0=X$, $X_1=\varnothing$, or $X_0=\varnothing$, $X_1=X$. In the first case, $\mathcal{F}(X)\cong A$; in the second, $\mathcal{F}(X)\cong \Pi A$.
\end{lemma}

\begin{proof}
If $X_0=X$, the map $\theta\colon \mathcal{F}(X)\to A$, $f\mapsto f(\ast)$, is an isomorphism of super left $A$-modules. The second case is analogous.
\end{proof}

\begin{corollary}
Both $A$ and $\Pi A$ are super $A$-free modules.
\end{corollary}

We can now give the complete characterisation of free super modules.

\begin{proposition}\label{prop:free_char}
Let $A$ be a super $K$-algebra and $M$ a super left $A$-module. Then $M$ is super $A$-free if and only if there exist sets $I$ and $J$ such that
\[
M \cong A^{(I)} \oplus (\Pi A)^{(J)}.
\]
\end{proposition}

\begin{proof}
$(\Rightarrow)$ Suppose $M\cong \mathcal{F}(X)$ for some super set $X=X_0\sqcup X_1$. Define a map
\[
\sigma\colon \mathcal{F}(X) \longrightarrow A^{(X_0)} \oplus (\Pi A)^{(X_1)}
\]
by
\[
\sigma(f) := \bigl( (f(x_0))_{x_0\in X_0},\, (\tau_A f(x_1))_{x_1\in X_1} \bigr),
\]
where $\tau_A\colon A\to \Pi A$ is the identity map on underlying vector spaces, which reverses parity. This $\sigma$ is a morphism of super left $A$-modules. It is injective: if $\sigma(f)=\sigma(g)$, then $f(x_0)=g(x_0)$ for all $x_0\in X_0$, and $\tau_A f(x_1)=\tau_A g(x_1)$, hence $f=g$. It is surjective: given $(a_{x_0})\in A^{(X_0)}$ and $(b_{x_1})\in (\Pi A)^{(X_1)}$, define $h\colon X\to A$ by $h(x_0)=a_{x_0}$ and $h(x_1)=\tau_A^{-1}(b_{x_1})$. Then $\sigma(h)=((a_{x_0}), (b_{x_1}))$. Thus $\sigma$ is an isomorphism.

$(\Leftarrow)$ Suppose $M\cong A^{(I)}\oplus (\Pi A)^{(J)}$. Let $X=I\sqcup J$ with $X_0=I$ and $X_1=J$. The isomorphism above gives $\mathcal{F}(X)\cong A^{(I)}\oplus (\Pi A)^{(J)}\cong M$, so $M$ is free.
\end{proof}

Notice that the underlying left $A$-module of $\Pi A$ is isomorphic to $A$, but this isomorphism does not preserve the super grading. This is why both $A$ and $\Pi A$ appear as independent building blocks in the characterisation of free super modules.

Finally, we prove the fundamental property that every free super module is projective. This will be used later to characterise projective modules as direct summands of free ones.

\begin{lemma}\label{lem:lift_supersets}
Let $\varphi\colon X\to Y$ be a morphism of super sets and let $p\colon Z\to Y$ be an epimorphism of super sets. Then there exists a morphism of super sets $h\colon X\to Z$ such that $p\circ h=\varphi$.
\end{lemma}

\begin{proof}
For each $x\in X$, choose $z_x\in Z$ with $p(z_x)=\varphi(x)$. Since $p$ preserves parity, $z_x$ must have the same parity as $x$; otherwise $\varphi(x)$ would lie in both $Y_0$ and $Y_1$. Hence $h(x):=z_x$ defines a morphism of super sets with the desired property.
\end{proof}

\begin{proposition}\label{prop:free_projective}
Every super $A$-free module is projective.
\end{proposition}

\begin{proof}
It suffices to consider $P=\mathcal{F}(X)$. Let $f\colon N\to M$ be an epimorphism of super left $A$-modules and let $g\colon \mathcal{F}(X)\to M$ be any morphism. Consider the composition
\[
X \xrightarrow{\eta_X} \mathcal{R}(\mathcal{F}(X)) \xrightarrow{\mathcal{R}(g)} \mathcal{R}(M).
\]
Since epimorphisms in $s\mathcal{M}_A$ are surjective morphisms, $\mathcal{R}(f)$ is a surjective morphism of super sets. By Lemma~\ref{lem:lift_supersets}, there exists a morphism of super sets $h\colon X\to \mathcal{R}(N)$ such that $\mathcal{R}(f)\circ h = \mathcal{R}(g)\circ \eta_X$. By the adjunction (Proposition~\ref{prop:adjunction}), this $h$ corresponds uniquely to a super $A$-linear map $\bar h\colon \mathcal{F}(X)\to N$ such that $\mathcal{R}(\bar h)\circ \eta_X = h$. Then
\[
\mathcal{R}(f\bar h)\eta_X = \mathcal{R}(f)\mathcal{R}(\bar h)\eta_X = \mathcal{R}(f)h = \mathcal{R}(g)\eta_X.
\]
By the uniqueness in the adjunction, $f\bar h = g$. Therefore $\mathcal{F}(X)$ is projective.
\end{proof}

This concludes our study of free super modules. The characterisation of projective modules as direct summands of free modules follows directly from this and will be developed in the next section.

\section{Projective Super Modules}
\label{sec:projective}

Having established in Section~\ref{sec:free} that every free super module is projective (Proposition~\ref{prop:free_projective}), we now turn to the general theory of projective super modules. The category $s\mathcal{M}_A$ is abelian, so the usual homological characterisations of projectivity apply. However, we will give a self-contained treatment that explicitly uses the adjunction between $\mathcal{F}$ and $\mathcal{R}$.

We now establish that every super module admits a free resolution, i.e., an epimorphism from a free module. This is a standard consequence of the adjunction.

\begin{proposition}\label{prop:free_epimorphism}
Let $A$ be a super $K$-algebra and $M$ a super left $A$-module. Then there exist a super set $X$ and an epimorphism of super left $A$-modules $\pi\colon \mathcal{F}(X)\to M$.
\end{proposition}

\begin{proof}
Consider the identity morphism of super sets $1_{\mathcal{R}(M)}\colon \mathcal{R}(M)\to \mathcal{R}(M)$. Since $\mathcal{R}$ is right adjoint to $\mathcal{F}$, there is a unique morphism of super left $A$-modules $\pi\colon \mathcal{F}(\mathcal{R}(M))\to M$ such that the diagram
\[
\begin{tikzcd}
\mathcal{R}(M) \arrow[d, "\eta_{\mathcal{R}(M)}"'] \arrow[r, "1_{\mathcal{R}(M)}"] & \mathcal{R}(M) \\
\mathcal{R}(\mathcal{F}(\mathcal{R}(M))) \arrow[ru, "\mathcal{R}(\pi)"'] &
\end{tikzcd}
\]
commutes. Thus $\mathcal{R}(\pi)$ is a split epimorphism of super sets, hence an epimorphism. Since $\mathcal{R}$ is faithful, $\pi$ itself is an epimorphism of super left $A$-modules.
\end{proof}

With these tools at hand, we can give the standard equivalent characterisations of projective super modules.

\begin{proposition}\label{prop:proj_characterizations}
Let $A$ be a super $K$-algebra and let $P$ be a super left $A$-module. The following are equivalent:
\begin{enumerate}
\item $P$ is a projective super $A$-module.
\item $P$ is a direct summand of a super $A$-free module.
\item Every epimorphism $f\colon M\to P$ of super left $A$-modules is a split epimorphism.
\end{enumerate}
\end{proposition}

\begin{proof}
$(1)\Rightarrow(2)$. By Proposition~\ref{prop:free_epimorphism}, there exists an epimorphism $\pi\colon \mathcal{F}(X)\to P$ from a free module. Since $P$ is projective, there is a morphism $h\colon P\to \mathcal{F}(X)$ such that $\pi h = 1_P$. Hence $\pi$ is a split epimorphism. As $s\mathcal{M}_A$ is abelian, this gives
\[
\mathcal{F}(X) \cong \ker(\pi) \oplus P.
\]
Thus $P$ is a direct summand of a free module.

$(2)\Rightarrow(3)$. Suppose $P$ is a direct summand of a free module, so there exist a super left $A$-module $Q$ and a super set $X$ such that $Q\oplus P \cong \mathcal{F}(X)$. Let $f\colon M\to P$ be an epimorphism. Since $Q\oplus P$ is free, it is projective by Proposition~\ref{prop:free_projective}. Let $\pi\colon Q\oplus P\to P$ be the canonical projection. By projectivity of $Q\oplus P$, there exists $h\colon Q\oplus P\to M$ such that $f h = \pi$. Let $\bar\pi\colon P\to Q\oplus P$ be the canonical splitting of $\pi$, so $\pi\bar\pi=1_P$. Define $\bar f:=h\bar\pi\colon P\to M$. Then
\[
f\bar f = f h \bar\pi = \pi \bar\pi = 1_P.
\]
Thus $f$ is a split epimorphism.

$(3)\Rightarrow(1)$. Assume that every epimorphism $M\to P$ of super left $A$-modules is a split epimorphism. By Proposition~\ref{prop:free_epimorphism}, there exists an epimorphism
\[
\pi\colon \mathcal{F}(X)\longrightarrow P
\]
from a free module. By hypothesis, $\pi$ splits, so there is a morphism
\[
s\colon P\longrightarrow \mathcal{F}(X)
\]
such that $\pi s = 1_P$.

Now let $g\colon P\to M$ be any morphism and let $f\colon N\to M$ be an epimorphism of super left $A$-modules. Since $\mathcal{F}(X)$ is free, it is projective by Proposition~\ref{prop:free_projective}. Consider the composition
\[
g\pi\colon \mathcal{F}(X)\longrightarrow M.
\]
By projectivity of $\mathcal{F}(X)$, there exists a morphism
\[
h\colon \mathcal{F}(X)\longrightarrow N
\]
such that $f h = g\pi$. Define
\[
\bar h := h s\colon P\longrightarrow N.
\]
Then
\[
f\bar h = f h s = g\pi s = g.
\]
Therefore $P$ is projective.
\end{proof}

Finally, we give a concrete criterion for projectivity in terms of dual bases, which is often useful in explicit computations.

\begin{proposition}\label{prop:dual_basis}
Let $A$ be a super $K$-algebra and let $P$ be a super left $A$-module. Then $P$ is projective if and only if there exist sets $\{e_i\}_{i\in I}\subseteq P_0$, $\{\bar e_j\}_{j\in J}\subseteq P_1$, together with families
\[
\{f_i\in s\Hom_A(P,A)\}_{i\in I},\qquad
\{\bar f_j\in s\Hom_A(P,\Pi A)\}_{j\in J},
\]
such that for every $p\in P$:
\begin{itemize}[leftmargin=*]
\item $f_i(p)\neq 0$ only for finitely many $i\in I$,
\item $\bar f_j(p)\neq 0$ only for finitely many $j\in J$, and
\item $p=\displaystyle\sum_{i\in I} f_i(p)e_i + \sum_{j\in J} \tau_{\Pi A}\bigl(\bar f_j(p)\bigr)\,\bar e_j$,
\end{itemize}
where $\tau_{\Pi A}\colon \Pi A \to A$ is the inverse of the parity-shift identification.
\end{proposition}

\begin{proof}
We first fix some notation. Let $X=X_0\sqcup X_1$ be a super set. Recall the canonical isomorphism
\[
\sigma\colon \mathcal{F}(X)\longrightarrow A^{(X_0)}\oplus (\Pi A)^{(X_1)},
\]
given by
\[
\sigma(f)=\bigl((f(x_0))_{x_0\in X_0},(\tau_A f(x_1))_{x_1\in X_1}\bigr),
\]
where $\tau_A\colon A\to \Pi A$ is the identity on underlying vector spaces (so it reverses parity). Let $\tau_{\Pi A}=\tau_A^{-1}\colon \Pi A\to A$. Let
\[
\rho_A\colon A^{(X_0)}\oplus (\Pi A)^{(X_1)}\to A^{(X_0)},\qquad
\rho_{\Pi A}\colon A^{(X_0)}\oplus (\Pi A)^{(X_1)}\to (\Pi A)^{(X_1)}
\]
be the canonical projections, and for $x_0\in X_0$, $x_1\in X_1$, let
\[
\operatorname{ev}_{x_0}\colon A^{(X_0)}\to A,\qquad
\bar{\operatorname{ev}}_{x_1}\colon (\Pi A)^{(X_1)}\to \Pi A
\]
be the evaluations at $x_0$ and $x_1$, respectively.

$(\Rightarrow)$ Assume $P$ is projective. By Proposition~\ref{prop:proj_characterizations}, $P$ is a direct summand of a free module. Thus there exist a super set $X$ and morphisms of super left $A$-modules
\[
\pi\colon \mathcal{F}(X)\to P,\qquad s\colon P\to \mathcal{F}(X)
\]
such that $\pi s=1_P$.

For each $x_0\in X_0$, set
\[
e_{x_0}:=\pi(\delta_{x_0})\in P_0,
\]
and for each $x_1\in X_1$, set
\[
\bar e_{x_1}:=\pi(\delta_{x_1})\in P_1.
\]
Define
\[
f_{x_0}:=\operatorname{ev}_{x_0}\circ \rho_A\circ \sigma\circ s\colon P\to A,
\]
and
\[
\bar f_{x_1}:=\bar{\operatorname{ev}}_{x_1}\circ \rho_{\Pi A}\circ \sigma\circ s\colon P\to \Pi A.
\]
Since all the maps involved are morphisms of super left $A$-modules, we have $f_{x_0}\in s\operatorname{Hom}_A(P,A)$ and $\bar f_{x_1}\in s\operatorname{Hom}_A(P,\Pi A)$.

Now fix $p\in P$. Since $s(p)\in \mathcal{F}(X)$ has finite support, we can write uniquely
\[
s(p)=\sum_{x_0\in X_0} a_{x_0}\delta_{x_0}+\sum_{x_1\in X_1} a_{x_1}\delta_{x_1},
\]
with $a_{x_0},a_{x_1}\in A$ and only finitely many nonzero. Applying $\sigma$, we obtain
\[
\sigma(s(p))=\bigl((a_{x_0})_{x_0\in X_0},(\tau_A a_{x_1})_{x_1\in X_1}\bigr).
\]
Hence
\[
f_{x_0}(p)=\operatorname{ev}_{x_0}\bigl((a_{x_0})_{x_0\in X_0}\bigr)=a_{x_0},
\]
and
\[
\bar f_{x_1}(p)=\bar{\operatorname{ev}}_{x_1}\bigl((\tau_A a_{x_1})_{x_1\in X_1}\bigr)=\tau_A a_{x_1}.
\]
Therefore $\tau_{\Pi A}(\bar f_{x_1}(p))=a_{x_1}$. Finally,
\[
\pi(s(p))=\sum_{x_0\in X_0} a_{x_0}e_{x_0}+\sum_{x_1\in X_1} a_{x_1}\bar e_{x_1}
=\sum_{x_0\in X_0} f_{x_0}(p)e_{x_0}
+\sum_{x_1\in X_1} \tau_{\Pi A}(\bar f_{x_1}(p))\bar e_{x_1}.
\]
Since $\pi s=1_P$, the left-hand side is $p$. This proves the required identity. The finiteness conditions follow from the fact that $s(p)$ has finite support.

$(\Leftarrow)$ Conversely, suppose there exist families $\{e_i\}_{i\in I}\subseteq P_0$, $\{\bar e_j\}_{j\in J}\subseteq P_1$, $\{f_i\in s\operatorname{Hom}_A(P,A)\}_{i\in I}$, and $\{\bar f_j\in s\operatorname{Hom}_A(P,\Pi A)\}_{j\in J}$ satisfying the stated conditions. Let $X=X_0\sqcup X_1$ be the super set with $X_0=I$ and $X_1=J$. Define a morphism of super sets
\[
h\colon X\to \mathcal{R}(P)
\]
by $h(i):=e_i$ for $i\in I$ and $h(j):=\bar e_j$ for $j\in J$. By the adjunction (Proposition~\ref{prop:adjunction}), there exists a unique morphism of super left $A$-modules
\[
\pi\colon \mathcal{F}(X)\to P
\]
such that $\pi(\delta_i)=e_i$ for all $i\in I$ and $\pi(\delta_j)=\bar e_j$ for all $j\in J$.

Define a map
\[
\bar\pi\colon P\to \mathcal{F}(X)
\]
by
\[
\bar\pi(p):=\sum_{i\in I} f_i(p)\delta_i
+\sum_{j\in J} \tau_{\Pi A}\bigl(\bar f_j(p)\bigr)\delta_j.
\]
The finiteness conditions ensure that this is a finite sum for each $p$, so $\bar\pi$ is well defined. We claim that $\bar\pi$ is a morphism of super left $A$-modules. Indeed, for homogeneous $a\in A$ and $p\in P$, using the $A$-linearity of $f_i$ and $\bar f_j$, and the fact that $\tau_{\Pi A}(a x)=a\tau_{\Pi A}(x)$ for all $x\in \Pi A$, we get
\[
\bar\pi(ap)=\sum_{i\in I} f_i(ap)\delta_i+\sum_{j\in J}\tau_{\Pi A}\bigl(\bar f_j(ap)\bigr)\delta_j
=a\bar\pi(p).
\]
The parity preservation is also immediate from the grading. Thus $\bar\pi\in s\operatorname{Hom}_A(P,\mathcal{F}(X))$.

Finally, for every $p\in P$,
\[
\pi\bar\pi(p)
=\sum_{i\in I} f_i(p)\pi(\delta_i)
+\sum_{j\in J}\tau_{\Pi A}\bigl(\bar f_j(p)\bigr)\pi(\delta_j)
=\sum_{i\in I} f_i(p)e_i
+\sum_{j\in J}\tau_{\Pi A}\bigl(\bar f_j(p)\bigr)\bar e_j
=p,
\]
by the assumed identity. Hence $\pi$ is a split epimorphism, so $P$ is a direct summand of the free module $\mathcal{F}(X)$. By Proposition~\ref{prop:proj_characterizations}, $P$ is projective. This completes the proof.
\end{proof}

\medskip

We conclude this section by recording two standard facts about projective objects in abelian categories, which therefore hold in $s\mathcal{M}_A$. Their proofs are purely categorical and can be found in any standard reference on homological algebra, such as \cite{weibel1994introduction}.

\begin{corollary}\label{cor:proj_standard}
Let $A$ be a super $K$-algebra. In the abelian category $s\mathcal{M}_A$:
\begin{enumerate}
\item Any coproduct (direct sum) of projective supermodules is projective.
\item Any direct summand of a projective supermodule is projective.
\end{enumerate}
\end{corollary}

\begin{proof}
These are standard facts in any abelian category, and we omit the proofs.
\end{proof}

\section{Maximal Graded Left Ideals}
\label{sec:maximal_left_ideals}

Throughout this section, $A = A_0 \oplus A_1$ denotes a unital super $K$-algebra, with $\operatorname{char} K \neq 2$ when explicitly stated. Our goal is to establish the foundational results on maximal graded left ideals and the graded Jacobson radical that will be needed in the sequel for the study of graded local superalgebras and the Kaplansky theorem for supermodules. The main result of this section is a bijection between the maximal left ideals of $A_0$ and the maximal graded left ideals of $A$ (Theorem~\ref{thm:correspondence}), from which the relation between the graded Jacobson radical of $A$ and the ordinary Jacobson radical of $A_0$ will follow.

\subsection{Ordinary and graded left ideals}

\begin{definition}\label{def:left_ideals}
A \emph{left ideal} of $A$ (in the ordinary sense) is a left $A$-submodule $I$ of the underlying algebra $A$; that is, a $K$-subspace $I \subseteq A$ such that $AI \subseteq I$. A left ideal $I$ is called \emph{graded} (or \emph{super left ideal}) if $I = I_0 \oplus I_1$ with $I_i \subseteq A_i$; equivalently, $I$ is a super left $A$-submodule of $A$.
\end{definition}

Clearly every graded left ideal is an ordinary left ideal; the converse fails in general, as the following example shows.

\begin{example}\label{ex:ordinary_vs_graded}
Let $K$ be a field with $\operatorname{char} K \neq 2$, and consider the super algebra $A = K[u]/(u^2-1)$ with $A_0 = K$ and $A_1 = Ku$. As an ordinary algebra $A \cong K \times K$ via $a + bu \mapsto (a+b, a-b)$, so the ordinary maximal left ideals of $A$ are $(1+u)$ and $(1-u)$. Neither of these is graded, since $1 \pm u$ is not homogeneous.

The only proper graded left ideal of $A$ is $0$: indeed, if $M = M_0 \oplus M_1$ is a graded left ideal with $M_0 = A_0 = K$, then $A_1 \cdot A_0 \subseteq M_1$ forces $M_1 = A_1$, so $M = A$; and if $M_0 = 0$, then $A_1 \cdot M_1 \subseteq M_0 = 0$ forces $M_1 = 0$ (since $A_1^2 = K \neq 0$), so $M = 0$. Thus the maximal ordinary left ideals and the maximal graded left ideals of $A$ do not coincide.
\end{example}

\begin{definition}\label{def:maximal_ideals}
An ordinary left ideal $M \subsetneq A$ is \emph{maximal} if the only left ideals containing $M$ are $M$ and $A$. A graded left ideal $M \subsetneq A$ is \emph{maximal graded} if the only graded left ideals containing $M$ are $M$ and $A$. Maximal right and two-sided ideals are defined analogously.
\end{definition}

\begin{proposition}\label{prop:existence_maximal_graded_left_ideal}
Let $A$ be a unital super $K$-algebra with $A \neq 0$. Then every proper graded left ideal of $A$ is contained in a maximal graded left ideal. In particular, $A$ has at least one maximal graded left ideal.
\end{proposition}

\begin{proof}
Let $I$ be a proper graded left ideal of $A$ and consider
\[
\mathcal{S} = \{ J \mid J \text{ is a graded left ideal of } A,\; I \subseteq J \subsetneq A \}.
\]
This set is nonempty since $I \in \mathcal{S}$. Order $\mathcal{S}$ by inclusion and let $\{J_\lambda\}_{\lambda\in\Lambda}$ be a chain in $\mathcal{S}$. Put $J = \bigcup_{\lambda} J_\lambda$.

We claim that $J \in \mathcal{S}$. First, $J$ is a graded subspace: since each $J_\lambda = (J_\lambda)_0 \oplus (J_\lambda)_1$, we have $J = J_0 \oplus J_1$ where $J_i = \bigcup_\lambda (J_\lambda)_i$ is a subspace of $A_i$. Second, $J$ is a graded left ideal: if $a \in A_i$ and $x \in J_j$, then $x \in J_\lambda$ for some $\lambda$, and since $J_\lambda$ is a left ideal, $ax \in J_\lambda \subseteq J$. Third, $J$ is proper: if $J = A$, then $1_A \in J_\lambda$ for some $\lambda$, forcing $J_\lambda = A$, a contradiction.

Therefore $J$ is an upper bound for the chain, and by Zorn's lemma $\mathcal{S}$ has a maximal element $M$, which is a maximal graded left ideal containing $I$. Taking $I = 0$ yields the existence of a maximal graded left ideal.
\end{proof}

The same argument applies to graded right ideals and graded two-sided ideals.

\subsection{Products of odd elements}

We now record a basic fact about the odd part of a supercommutative superalgebra, corrected from the naive assertion that $A_1^2 = 0$.

\begin{lemma}\label{lem:A1_squared_nil}
Let $A = A_0 \oplus A_1$ be a supercommutative super $K$-algebra with $\operatorname{char} K \neq 2$. Then
\[
A_1^2 \subseteq \operatorname{Nil}(A_0) \subseteq J(A_0),
\]
where $\operatorname{Nil}(A_0)$ denotes the set of nilpotent elements of $A_0$ and $J(A_0)$ its Jacobson radical.
\end{lemma}

\begin{proof}
Since $A$ is supercommutative, its even part $A_0$
is a commutative ring. For every $x\in A_1$,
supercommutativity gives
\[
x^2=-x^2.
\]
As $\operatorname{char}K\neq2$, we obtain $x^2=0$.

For $x,y\in A_1$, it follows that
\[
(xy)^2=xyxy=-x^2y^2=0.
\]
Thus every product of two odd elements is nilpotent
in $A_0$. Since the nilpotent elements of a commutative
ring form an ideal, every finite sum of such products
is also nilpotent. Consequently,
\[
A_1^2\subseteq\operatorname{Nil}(A_0).
\]

Finally, let $z\in A_0$ satisfy $z^n=0$. For every
$r\in A_0$, commutativity gives $(rz)^n=0$, and
\[
(1-rz)^{-1}
=
1+rz+\cdots+(rz)^{n-1}.
\]
The Jacobson radical criterion therefore implies
$z\in J(A_0)$. Hence
\[
A_1^2\subseteq\operatorname{Nil}(A_0)
\subseteq J(A_0).
\]
\end{proof}

The inclusion $A_1^2 \subseteq \operatorname{Nil}(A_0)$ is strict in general: $A_1^2 = 0$ is \emph{not} forced by supercommutativity. Indeed, let $V$ be a two-dimensional $K$-vector space with basis $\{e_1, e_2\}$ and let $A = \bigwedge V$ be the exterior algebra, which is supercommutative with $A_0 = K \oplus K(e_1 e_2)$ and $A_1 = K e_1 \oplus K e_2$. Then $A_1^2 = K(e_1 e_2) \neq 0$, although $(e_1 e_2)^2 = 0$. Thus only the inclusion $A_1^2 \subseteq \operatorname{Nil}(A_0)$ holds; the stronger assertion $A_1^2 = 0$ is false.

\subsection{The construction $\Phi$}

We now introduce a construction that relates the left ideals of $A_0$ to the graded left ideals of $A$.

\begin{definition}\label{def:sharp}
Let $L$ be a left ideal of $A_0$. Define
\[
L^\sharp := \{ x \in A_1 \mid A_1 x \subseteq L \},
\]
and set
\[
\Phi(L) := L \oplus L^\sharp.
\]
\end{definition}

\begin{proposition}\label{prop:Phi_largest}
For every left ideal $L$ of $A_0$, the set $\Phi(L)$ is the largest graded left ideal of $A$ whose even part is $L$.
\end{proposition}

\begin{proof}
We first verify that $\Phi(L)$ is a graded left ideal of $A$. Let $a \in A_i$ and $x \in \Phi(L)_j$.

\begin{itemize}[leftmargin=*]
\item If $i = 0$, $j = 0$: $a \in A_0$, $x \in L$, so $ax \in L$ since $L$ is a left ideal of $A_0$.

\item If $i = 0$, $j = 1$: $a \in A_0$, $x \in L^\sharp$. Then $ax \in A_1$, and for any $z \in A_1$ we have $z(ax) = (za)x \in A_1 x \subseteq L$ (since $za \in A_1$ and $x \in L^\sharp$). Hence $ax \in L^\sharp$.

\item If $i = 1$, $j = 0$: $a \in A_1$, $x \in L$. Then $ax \in A_1$, and for any $z \in A_1$ we have $z(ax) = (za)x \in L$ since $za \in A_0$ and $L$ is a left ideal of $A_0$. Hence $ax \in L^\sharp$.

\item If $i = 1$, $j = 1$: $a \in A_1$, $x \in L^\sharp$. Then $ax \in A_0$, and since $x \in L^\sharp$ and $a \in A_1$, we have $ax \in A_1 x \subseteq L$.
\end{itemize}

Thus $\Phi(L)$ is a graded left ideal of $A$, and its even part is clearly $L$.

For maximality, let $N = N_0 \oplus N_1$ be a graded left ideal of $A$ with $N_0 = L$. For any $x \in N_1$ and any $z \in A_1$, we have $zx \in A_0 \cap N = N_0 = L$; hence $x \in L^\sharp$. Thus $N_1 \subseteq L^\sharp$ and $N \subseteq \Phi(L)$.
\end{proof}

\subsection{Correspondence between maximal left ideals}

We now prove the main result of this section, which does not require supercommutativity.

\begin{theorem}\label{thm:correspondence}
Let $A = A_0 \oplus A_1$ be a unital super $K$-algebra. The assignment $L \mapsto \Phi(L)$ gives a bijection
\[
\{ \text{maximal left ideals of } A_0 \} \longleftrightarrow \{ \text{maximal graded left ideals of } A \},
\]
with inverse $M \mapsto M \cap A_0$.
\end{theorem}

\begin{proof}
Let $\mathfrak{m}$ be a maximal left ideal of $A_0$. We show that $\Phi(\mathfrak{m})$ is a maximal graded left ideal of $A$. Let $N = N_0 \oplus N_1$ be a graded left ideal with $\Phi(\mathfrak{m}) \subseteq N \subsetneq A$. Then $\mathfrak{m} = \Phi(\mathfrak{m})_0 \subseteq N_0 \subseteq A_0$. By maximality of $\mathfrak{m}$, either $N_0 = \mathfrak{m}$ or $N_0 = A_0$. If $N_0 = A_0$, then $1_A \in N_0 \subseteq N$, so $N = A$, a contradiction. Thus $N_0 = \mathfrak{m}$. Since $\Phi(\mathfrak{m}) \subseteq N$, we have $\mathfrak{m}^\sharp \subseteq N_1$; but $N_1 \subseteq \mathfrak{m}^\sharp$ by the maximality argument of Proposition~\ref{prop:Phi_largest}. Hence $N_1 = \mathfrak{m}^\sharp$ and $N = \Phi(\mathfrak{m})$. Thus $\Phi(\mathfrak{m})$ is maximal graded.

Conversely, let $M$ be a maximal graded left ideal of $A$ and put $M_0 = M \cap A_0$. By Proposition~\ref{prop:Phi_largest}, $M \subseteq \Phi(M_0)$ since $M$ is graded with even part $M_0$. Since $\Phi(M_0)$ is a graded left ideal and $M$ is maximal graded, we must have $M = \Phi(M_0)$ (note that $\Phi(M_0) \neq A$, since otherwise $M_0 = A_0$, contradicting $M \neq A$).

It remains to show that $M_0$ is a maximal left ideal of $A_0$. Suppose not; then there exists a left ideal $\mathfrak{n}$ of $A_0$ with $M_0 \subsetneq \mathfrak{n} \subsetneq A_0$. Then $\Phi(\mathfrak{n})$ is a graded left ideal of $A$ with even part $\mathfrak{n} \supsetneq M_0$, hence $\Phi(\mathfrak{n}) \supsetneq \Phi(M_0) = M$. Also $\Phi(\mathfrak{n}) \neq A$ since its even part $\mathfrak{n} \neq A_0$. This contradicts the maximality of $M$. Hence $M_0$ is maximal.

Finally, the assignments are mutually inverse: for a maximal left ideal $\mathfrak{m}$ of $A_0$, $\Phi(\mathfrak{m}) \cap A_0 = \mathfrak{m}$; and for a maximal graded left ideal $M$ of $A$, $\Phi(M \cap A_0) = M$.
\end{proof}

\subsection{The supercommutative case}

In the supercommutative case, the construction $\Phi$ simplifies and one recovers the classical description of maximal graded left ideals.

\begin{corollary}\label{cor:supercommutative_case}
Let $A$ be a supercommutative super $K$-algebra with $\operatorname{char} K \neq 2$. Then the maximal graded left ideals of $A$ are precisely those of the form
\[
\mathfrak{m} \oplus A_1,
\]
where $\mathfrak{m}$ is a maximal left ideal of $A_0$.
\end{corollary}

\begin{proof}
By Lemma~\ref{lem:A1_squared_nil}, $A_1^2 \subseteq \operatorname{Nil}(A_0) \subseteq J(A_0) \subseteq \mathfrak{m}$ for every maximal left ideal $\mathfrak{m}$ of $A_0$. Hence for any $x \in A_1$ and any $z \in A_1$, we have $zx \in A_1^2 \subseteq \mathfrak{m}$, so $x \in \mathfrak{m}^\sharp$. Thus $\mathfrak{m}^\sharp = A_1$ and $\Phi(\mathfrak{m}) = \mathfrak{m} \oplus A_1$ by Theorem~\ref{thm:correspondence}.
\end{proof}

\begin{observation}\label{rem:bilaterality}
Let $A$ be a supercommutative super $K$-algebra,
where $\operatorname{char}K\neq 2$.

Every graded left ideal $I$ of $A$ is two-sided.
Indeed, for homogeneous elements $x\in I$ and
$a\in A$, supercommutativity gives
\[
xa=(-1)^{|x||a|}ax\in I.
\]
The assertion follows by decomposing arbitrary
elements into their homogeneous components.

Moreover,
\[
N:=A_1^2\oplus A_1
\]
is a nil two-sided ideal of $A$. Here $A_1^2$
denotes the additive subgroup generated by
products of two odd elements.

To check that $N$ is an ideal, note that
\[
A_0A_1^2\subseteq A_1^2,\qquad
A_0A_1\subseteq A_1,\qquad
A_1A_1^2\subseteq A_1,\qquad
A_1A_1\subseteq A_1^2.
\]
Thus $N$ is a graded left ideal, and hence
is two-sided by the preceding argument.

By Lemma~\ref{lem:A1_squared_nil}, each
$a\in A_1^2$ is nilpotent. If $b\in A_1$,
then $b^2=0$ and $ab=ba$. Choosing $m\ge 1$
such that $a^m=0$, we obtain
\[
(a+b)^{m+1}
=a^{m+1}+(m+1)a^m b=0.
\]
Therefore every element of $N$ is nilpotent.

Finally, $N\subseteq J(A)$, where $J(A)$
denotes the ordinary Jacobson radical.
Indeed, for every $n\in N$ and $c\in A$,
the element $cn$ belongs to the nil ideal $N$.
Hence $1-cn$ is invertible, and the
Jacobson radical criterion gives $n\in J(A)$.
In particular,
\[
A_1\subseteq J(A).
\]
\end{observation}

\subsection{The graded Jacobson radical}

\begin{definition}\label{def:graded_jacobson}
The \emph{graded Jacobson radical} of $A$ is
\[
J_{\mathrm{gr}}(A) := \bigcap \{ M \mid M \text{ is a maximal graded left ideal of } A \}.
\]
\end{definition}

\begin{proposition}\label{prop:J_gr_formula}
With the above notation,
\[
J_{\mathrm{gr}}(A) = J(A_0) \oplus J(A_0)^\sharp,
\]
where $J(A_0)$ is the Jacobson radical of $A_0$. In particular,
\[
J_{\mathrm{gr}}(A) \cap A_0 = J(A_0).
\]
\end{proposition}

\begin{proof}
By Theorem~\ref{thm:correspondence},
\[
J_{\mathrm{gr}}(A) = \bigcap_{\mathfrak{m}\text{ max}} \Phi(\mathfrak{m}) = \bigcap_{\mathfrak{m}} (\mathfrak{m} \oplus \mathfrak{m}^\sharp) = \left( \bigcap_\mathfrak{m} \mathfrak{m} \right) \oplus \left( \bigcap_\mathfrak{m} \mathfrak{m}^\sharp \right).
\]
The first factor is $J(A_0)$. For the second, observe that
\[
\bigcap_\mathfrak{m} \mathfrak{m}^\sharp = \{ x \in A_1 \mid A_1 x \subseteq \mathfrak{m} \text{ for all maximal } \mathfrak{m} \} = \{ x \in A_1 \mid A_1 x \subseteq J(A_0) \} = J(A_0)^\sharp.
\]
Hence $J_{\mathrm{gr}}(A) = J(A_0) \oplus J(A_0)^\sharp$, and taking the even part gives $J_{\mathrm{gr}}(A) \cap A_0 = J(A_0)$.
\end{proof}

\begin{proposition}\label{prop:J_gr_two_sided}
The graded Jacobson radical $J_{\mathrm{gr}}(A)$ is a
two-sided graded ideal. More precisely,
\[
J_{\mathrm{gr}}(A)
=
\bigcap_{S}\operatorname{Ann}_A(S),
\]
where $S$ ranges over the simple graded left $A$-modules and
\[
\operatorname{Ann}_A(S)
:=
\{a\in A:as=0\text{ for every }s\in S\}.
\]
\end{proposition}

\begin{proof}
Put $J:=J_{\mathrm{gr}}(A)$.

We first show that $J$ annihilates every simple graded
left $A$-module $S$. Let $s\in S$ be a nonzero homogeneous
element. The submodule $As$ is nonzero and graded, so
simplicity gives $As=S$. Consider the surjective
$A$-linear map
\[
\theta_s:A\longrightarrow S,\qquad a\longmapsto as.
\]
This map is homogeneous of degree $|s|$. Its kernel
\[
M_s:=\{a\in A:as=0\}
\]
is therefore a graded left ideal.

Moreover, $M_s$ is maximal among proper graded left ideals.
Indeed, if $L$ is a graded left ideal properly containing
$M_s$, then $\theta_s(L)$ is a nonzero graded submodule of
$S$, hence equals $S$. Since $M_s\subseteq L$, surjectivity
of the restriction $\theta_s|_L$ implies $L=A$.

By the definition of $J$, we have $J\subseteq M_s$.
Thus $Js=0$ for every homogeneous $s\in S$. Since every
element of $S$ is a sum of homogeneous elements, $JS=0$.
Consequently,
\[
J\subseteq\bigcap_S\operatorname{Ann}_A(S).
\]

Conversely, suppose that $a\in A$ annihilates every simple
graded left $A$-module. If $M$ is a maximal graded left
ideal of $A$, then $A/M$ is a simple graded left module.
Hence
\[
a(1_A+M)=a+M=0,
\]
so $a\in M$. Intersecting over all maximal graded left
ideals gives $a\in J$. This proves the stated equality.

For every left $A$-module $S$, its annihilator is a
two-sided ideal: if $a\in\operatorname{Ann}_A(S)$ and
$b\in A$, then for every $s\in S$,
\[
(ba)s=b(as)=0,
\qquad
(ab)s=a(bs)=0.
\]
Therefore $J$, being an intersection of such annihilators,
is a two-sided ideal. Finally, $J$ is graded because,
by definition, it is an intersection of graded left ideals.
\end{proof}

\begin{corollary}[Supercommutative case]\label{cor:J_gr_supercomm}
If $A$ is supercommutative with $\operatorname{char} K \neq 2$, then
\[
J_{\mathrm{gr}}(A) = J(A_0) \oplus A_1.
\]
\end{corollary}

\begin{proof}
By Corollary~\ref{cor:supercommutative_case}, every maximal graded left ideal of $A$ has the form $\mathfrak{m} \oplus A_1$ with $\mathfrak{m}$ maximal in $A_0$. Therefore
\[
J_{\mathrm{gr}}(A) = \bigcap_{\mathfrak{m}} (\mathfrak{m} \oplus A_1) = \left(\bigcap_{\mathfrak{m}} \mathfrak{m}\right) \oplus A_1 = J(A_0) \oplus A_1. \qedhere
\]
\end{proof}

In the supercommutative case with $\operatorname{char} K \neq 2$, the nil ideal $A_1^2 \oplus A_1$ of Observation~\ref{rem:bilaterality} is contained in the ordinary Jacobson radical $J(A)$, and one has $J(A) \cap A_0 = J(A_0)$; consequently $J(A) = J_{\mathrm{gr}}(A)$. Thus, in the supercommutative case, the graded Jacobson radical coincides with the ordinary one, and the graded local superalgebras are precisely those whose even part is local. This is the key input for the equivalence
\[
A \text{ is graded local} \iff A_0 \text{ is local},
\]
which will be used in the next section.
 
\section{Graded Local Superalgebras}
\label{sec:left_local}

In this section we study locality in the graded
sense and distinguish it from locality of the
underlying ring. Throughout, $A$ denotes a nonzero
unital super $K$-algebra.

\begin{definition}\label{def:division_superalgebra}
A nonzero unital super $K$-algebra $D$ is a
\emph{division superalgebra} if every nonzero
homogeneous element of $D$ is invertible.
\end{definition}

We now give several examples of division superalgebras, illustrating the definition and the variety of structures that arise.

\begin{example}\label{ex:trivial_odd}
Let $D$ be a division $K$-algebra (in the ordinary sense). Consider $D$ as a super $K$-algebra with
\[
D_0 = D,\qquad D_1 = 0.
\]
Then every nonzero homogeneous element lies in $D_0=D$ and is invertible. Hence $D$ is a division superalgebra.
\end{example}

\begin{example}\label{ex:ku2}
Let $K$ be a field with $\operatorname{char} K\neq 2$. Let
\[
A = K[u]/(u^2-1),
\]
with the superalgebra structure given by $A_0 = K$ and $A_1 = K u$, where $u$ is odd. Then $A$ is a division superalgebra. Indeed, a nonzero homogeneous element is either a nonzero scalar $\lambda\in K^\times$ or of the form $\lambda u$ with $\lambda\in K^\times$. In the latter case,
\[
(\lambda u)(\lambda^{-1}u) = \lambda\lambda^{-1} u^2 = 1,
\]
so $\lambda u$ is invertible with inverse $\lambda^{-1}u$.

Note that the underlying algebra is \emph{not} a division algebra. Indeed, since $\operatorname{char} K\neq 2$,
\[
(1+u)(1-u) = 1-u^2 = 0,
\]
so $1+u$ and $1-u$ are nonzero zero divisors. In fact, there is an isomorphism of $K$-algebras
\[
A \cong K\times K,\qquad a+bu \longmapsto (a+b,\;a-b).
\]
Thus $A$ is a division superalgebra but not a division algebra. This illustrates that the condition in Definition~\ref{def:division_superalgebra} only concerns homogeneous elements.

Also, $A$ is not supercommutative when $\operatorname{char} K\neq 2$: supercommutativity would force
\[
u^2 = (-1)^{1\cdot 1} u^2 = -u^2,
\]
hence $2u^2=0$, so $u^2=0$, contradicting $u^2=1$.
\end{example}

\begin{example}\label{ex:complex_super}
Let $K=\mathbb R$. Consider the complex numbers as a real superalgebra with
\[
A_0 = \mathbb R,\qquad A_1 = \mathbb R i,
\]
where $i^2=-1$. Then every nonzero homogeneous element is either a nonzero real number or of the form $\lambda i$ with $\lambda\in\mathbb R^\times$. The latter has inverse $-\lambda^{-1}i$, since
\[
(\lambda i)(-\lambda^{-1}i) = -\lambda\lambda^{-1} i^2 = -(-1) = 1.
\]
Hence $\mathbb C$ with this grading is a division superalgebra.
\end{example}

\begin{example}\label{ex:quaternions_super}
Let $K=\mathbb R$, and let $\mathbb H$ be the
quaternion algebra with basis $1,i,j,k$, where
\[
i^2=j^2=k^2=-1,\qquad ij=k,\qquad ji=-k.
\]
Equip $\mathbb H$ with the grading
\[
\mathbb H_0=\mathbb C=\mathbb R\oplus\mathbb R i,
\qquad
\mathbb H_1=\mathbb Cj=\mathbb Rj\oplus\mathbb Rk.
\]
The relation
\[
jz=\overline z\,j
\qquad (z\in\mathbb C)
\]
shows that this is a $\mathbb Z_2$-grading.

Every nonzero even element is invertible in
$\mathbb C$. For a nonzero odd element $zj$,
where $z\in\mathbb C^\times$, we have
\[
(zj)\bigl(-\overline z^{-1}j\bigr)
=-zz^{-1}j^2=1
\]
and
\[
\bigl(-\overline z^{-1}j\bigr)(zj)
=-\overline z^{-1}\overline z\,j^2=1.
\]
Hence
\[
(zj)^{-1}=-\overline z^{-1}j,
\]
and $\mathbb H$ is a division superalgebra.
\end{example}

 \subsection{Graded locality and homogeneous units}

\begin{definition}\label{def:left_local}
A nonzero unital superalgebra $A$ is called
\emph{graded local} if it has a unique maximal
graded left ideal.
\end{definition}

Graded locality does not imply locality of the
underlying ring. For example, the superalgebra
$K[u]/(u^2-1)$, with $u$ odd and
$\operatorname{char}K\neq 2$, is a division
superalgebra, whereas its underlying ring is
isomorphic to $K\times K$.

We first record a basic fact about parity.
If a homogeneous element $x\in A_i$ is invertible,
then its inverse also belongs to $A_i$.
Indeed, writing $x^{-1}=y_0+y_1$, the equality
$x(y_0+y_1)=1$ gives $xy_{1-i}=0$.
Since $x$ is invertible, $y_{1-i}=0$.

\begin{lemma}\label{lem:lifting_units}
Let $A$ be a nonzero unital superalgebra and put
$J=J_{\mathrm{gr}}(A)$. A homogeneous element
$x\in A$ is invertible if and only if its image
in $A/J$ is invertible.
\end{lemma}

\begin{proof}
The forward implication is immediate.

Conversely, suppose that the image $\bar{x}$
is invertible. Its inverse is homogeneous of
the same parity as $\bar{x}$. Choose a
homogeneous lift $y\in A$ of that inverse,
with $|y|=|x|$. Then
\[
xy-1,\;yx-1\in J\cap A_0=J(A_0),
\]
where the equality follows from
Proposition~\ref{prop:J_gr_formula}.
Consequently, both $xy$ and $yx$ are units
of $A_0$.

Thus
\[
r=y(xy)^{-1},
\qquad
\ell=(yx)^{-1}y
\]
satisfy $xr=1$ and $\ell x=1$.
Since
\[
\ell=\ell(xr)=(\ell x)r=r,
\]
the element $x$ is invertible.
\end{proof}

The lemma concerns homogeneous elements.
It does not identify $J_{\mathrm{gr}}(A)$
with the ordinary Jacobson radical $J(A)$.

\begin{theorem}\label{thm:local_equivalences}
Let $A$ be a nonzero unital superalgebra and put
$J=J_{\mathrm{gr}}(A)$. The following conditions
are equivalent:
\begin{enumerate}
\item $A$ is graded local.
\item $A_0$ is a local ring.
\item $A/J$ is a division superalgebra.
\item For every nonzero homogeneous element
      $x\in A$, the element $x$ is invertible
      if and only if $x\notin J$.
\end{enumerate}
When these conditions hold, the unique maximal
graded left ideal is
\[
J=J(A_0)\oplus J(A_0)^\sharp.
\]
\end{theorem}

\begin{proof}
$(1)\Leftrightarrow(2)$.
By Theorem~\ref{thm:correspondence}, maximal
left ideals of $A_0$ correspond bijectively
to maximal graded left ideals of $A$.
The formula for $J$ follows from
Proposition~\ref{prop:J_gr_formula}.

$(1)\Rightarrow(3)$.
The ideal $J$ is the unique maximal graded
left ideal of $A$, and it is two-sided by
Proposition~\ref{prop:J_gr_two_sided}.
Hence $D=A/J$ has no nonzero proper graded
left ideals.

Let $0\neq x\in D$ be homogeneous.
The graded left ideal $Dx$ is nonzero,
so $Dx=D$. There is therefore a homogeneous
element $y$ of parity $|x|$ such that $yx=1$.
Since $y\neq 0$, the same argument gives
a homogeneous element $z$ such that $zy=1$.
It follows that
\[
z=z(yx)=(zy)x=x,
\]
and hence $xy=zy=1$.
Thus every nonzero homogeneous element
of $D$ is invertible.

$(3)\Rightarrow(4)$.
If $x\notin J$ is homogeneous, its image in
$A/J$ is nonzero and therefore invertible.
Lemma~\ref{lem:lifting_units} implies that
$x$ is invertible in $A$.
Conversely, no element of the proper ideal
$J$ can be invertible.

$(4)\Rightarrow(1)$.
Let $I$ be a proper graded left ideal of $A$.
Every nonzero homogeneous element of $I$
is non-invertible, and hence belongs to $J$.
Since $I$ is graded, this gives $I\subseteq J$.
Therefore $J$ contains every proper graded
left ideal and is itself proper, so it is
the unique maximal graded left ideal.
\end{proof}

\subsection{The supercommutative case}

\begin{corollary}\label{cor:supercommutative_local}
Let $A$ be a nonzero supercommutative super
$K$-algebra, where $\operatorname{char}K\neq 2$.
Then
\[
J_{\mathrm{gr}}(A)=J(A)=J(A_0)\oplus A_1.
\]
Moreover, the following conditions are equivalent:
\begin{enumerate}
\item $A$ is graded local.
\item The underlying ring of $A$ is local.
\item $A_0$ is local.
\end{enumerate}
Under these equivalent conditions,
\[
A/J_{\mathrm{gr}}(A)\cong A_0/J(A_0)
\]
is a field concentrated in even degree.
\end{corollary}

\begin{proof}
Consider the graded two-sided ideal
\[
N=A_1^2\oplus A_1.
\]
By Lemma~\ref{lem:A1_squared_nil}, every
element $a\in A_1^2$ is nilpotent.
If $b\in A_1$, then $b^2=0$ and $ab=ba$.
For $a^m=0$, the binomial formula gives
\[
(a+b)^{m+1}=a^{m+1}+(m+1)a^m b=0.
\]
Thus $N$ is a nil ideal.

A nil two-sided ideal is contained in the
ordinary Jacobson radical: if $n\in N$ and
$c\in A$, then $cn\in N$ is nilpotent, so
$1-cn$ is invertible. Hence $N\subseteq J(A)$.

Every ordinary maximal left ideal $M$ therefore
contains $A_1$, and consequently
\[
M=(M\cap A_0)\oplus A_1.
\]
In particular, $M$ is graded and is maximal
among proper graded left ideals.

Conversely, every maximal graded left ideal
is contained in an ordinary maximal left
ideal. Since the latter is graded, maximality
forces equality. The ordinary maximal left
ideals and the maximal graded left ideals
therefore coincide.

By Corollary~\ref{cor:supercommutative_case},
these ideals are precisely
$\mathfrak m\oplus A_1$, where $\mathfrak m$
ranges over the maximal ideals of $A_0$.
Taking intersections yields
\[
J(A)=J_{\mathrm{gr}}(A)=J(A_0)\oplus A_1.
\]
The equivalences now follow from
Theorem~\ref{thm:local_equivalences}.
If these conditions hold, $A_0$ is a
commutative local ring, so $A_0/J(A_0)$
is a field.
\end{proof}

\subsection{Parity of the residue quotient}

\begin{proposition}\label{prop:residue_parity}
Let $A$ be a graded local superalgebra and set
\[
D=A/J_{\mathrm{gr}}(A).
\]
Then $D$ is a division superalgebra and $D_0$
is a division ring. Moreover:
\begin{enumerate}
\item If $D_1\neq 0$, then every nonzero
      $v\in D_1$ is invertible and
      \[
      D_1=D_0v=vD_0.
      \]
\item $D_1\neq 0$ if and only if $A$ has an
      invertible odd element.
\end{enumerate}
\end{proposition}

\begin{proof}
By Theorem~\ref{thm:local_equivalences},
$D$ is a division superalgebra.
The inverse of a homogeneous unit has the
same parity, so every nonzero element of
$D_0$ has its inverse in $D_0$.
Thus $D_0$ is a division ring.

If $0\neq v\in D_1$, then $v^{-1}\in D_1$.
For every $w\in D_1$,
\[
wv^{-1},\;v^{-1}w\in D_0.
\]
The identities
\[
w=(wv^{-1})v=v(v^{-1}w)
\]
give $D_1=D_0v=vD_0$.

If $D_1\neq 0$, choose a nonzero $v\in D_1$
and a lift $u\in A_1$. By
Lemma~\ref{lem:lifting_units}, $u$ is invertible.
Conversely, an invertible odd element of $A$
has a nonzero invertible image in $D_1$.
\end{proof}
\section{The Graded Nakayama Lemma}
\label{sec:nakayama}

Throughout this section, $A=A_0\oplus A_1$ is a nonzero unital
superalgebra, all morphisms preserve parity, and
\[
J:=J_{\mathrm{gr}}(A).
\]
Recall that $J$ is a two-sided graded ideal.

\begin{lemma}\label{lem:simple_annihilated}
The ideal $J$ annihilates every simple graded left $A$-module.
\end{lemma}

\begin{proof}
Let $S$ be a simple graded left $A$-module, and let $s\in S$
be a nonzero homogeneous element. Since $As$ is a nonzero
graded submodule of $S$, we have $As=S$.

The map
\[
A\longrightarrow S,\qquad a\longmapsto as
\]
is surjective and homogeneous of degree $|s|$. Equivalently,
it is an even surjection from $A$ or $\Pi A$, according to
the parity of $s$. Its kernel
\[
M_s:=\{a\in A:as=0\}
\]
is a maximal graded left ideal of $A$. Hence $J\subseteq M_s$,
so $Js=0$.

Every element of $S$ is a sum of homogeneous elements.
Therefore $JS=0$.
\end{proof}

\begin{theorem}[Graded Nakayama lemma]\label{thm:nakayama}
Let $M$ be a finitely generated super left $A$-module,
and let $N$ be a graded submodule of $M$. If
\[
M=N+JM,
\]
then $M=N$. In particular, $JM=M$ implies $M=0$.
\end{theorem}

\begin{proof}
We first prove the last assertion. Suppose that $M\neq0$.
Since $M$ is finitely generated, it admits a maximal proper
graded submodule $L$.

Indeed, the union of a chain of proper graded submodules
is a graded submodule. If this union were $M$, a finite
generating set of $M$ would be contained in one member
of the chain, contradicting its properness. Zorn's lemma
therefore applies.

The quotient $M/L$ is a nonzero simple graded module.
By Lemma~\ref{lem:simple_annihilated},
\[
J(M/L)=0.
\]
However, $JM=M$ implies
\[
J(M/L)=(JM+L)/L=M/L,
\]
a contradiction. Thus $M=0$.

For the general assertion, apply this result to the finitely
generated graded module $M/N$. The hypothesis gives
\[
J(M/N)=(JM+N)/N=M/N,
\]
so $M/N=0$ and hence $M=N$.
\end{proof}

\begin{corollary}\label{cor:lifting_epimorphism}
Let $f:M\to N$ be an even morphism of super left $A$-modules,
with $N$ finitely generated. If the induced morphism
\[
\bar f:M/JM\longrightarrow N/JN
\]
is surjective, then $f$ is surjective.
\end{corollary}

\begin{proof}
Surjectivity of $\bar f$ means that
\[
N=f(M)+JN.
\]
Since $f(M)$ is a graded submodule of $N$, the graded
Nakayama lemma gives $N=f(M)$.
\end{proof}

\begin{proposition}\label{prop:local_free_cover}
Suppose that $A$ is graded local, and put $D=A/J$.
Let $M$ be a finitely generated super left $A$-module.
Choose a finite homogeneous $D$-basis of $M/JM$, consisting
of $m$ even elements and $n$ odd elements.

Any choice of homogeneous lifts of these basis elements,
with the same parities, determines an even epimorphism
\[
f:A^m\oplus(\Pi A)^n\longrightarrow M
\]
whose reduction modulo $J$ is an isomorphism.
\end{proposition}

\begin{proof}
The quotient $D$ is a division superalgebra. Every finitely
generated graded module over $D$ admits a finite homogeneous
basis: starting with a finite homogeneous generating set,
one removes a generator whenever there is a nontrivial
homogeneous relation. A nonzero homogeneous coefficient
is invertible, so such a relation expresses one generator
in terms of the others.

Let $p_1,\dots,p_m\in M_0$ and $q_1,\dots,q_n\in M_1$
be the chosen lifts. The universal property of the superfree
module gives an even morphism
\[
f:A^m\oplus(\Pi A)^n\longrightarrow M
\]
sending the standard homogeneous generators to these lifts.
By construction, its reduction is the isomorphism
\[
D^m\oplus(\Pi D)^n\longrightarrow M/JM
\]
determined by the chosen basis.
Corollary~\ref{cor:lifting_epimorphism} shows that $f$
is surjective.
\end{proof}

\begin{example}\label{rem:infinite_lifting}
The finite generation hypothesis in the graded Nakayama
lemma cannot be omitted. Moreover, a morphism between
infinitely generated projectives may induce an isomorphism
modulo the radical without itself being an isomorphism.

Let
\[
R=K[t]_{(t)},\qquad J(R)=tR,
\]
and regard $R$ as a superalgebra concentrated in even degree.
Let
\[
F=\bigoplus_{n\geq0}Re_n,
\]
with all $e_n$ even. Define
\[
\varphi:F\longrightarrow F,\qquad
\varphi(e_n)=e_n-te_{n+1}.
\]
Modulo $tF$, the map $\varphi$ induces the identity.

Nevertheless, $\varphi$ is not surjective. Indeed, if
\[
\varphi\left(\sum_{n=0}^{N}a_ne_n\right)=e_0,
\]
comparison of coefficients gives
\[
a_0=1,\qquad a_n=ta_{n-1}=t^n
\quad(1\leq n\leq N),
\]
whereas the coefficient of $e_{N+1}$ gives
\[
-ta_N=-t^{N+1}=0,
\]
which is impossible in $R$.

Consequently, the nonzero module
\[
C:=\operatorname{coker}\varphi
\]
satisfies $C=tC$: the defining relations in $C$ are
$[e_n]=t[e_{n+1}]$. Thus $J(R)C=C$ does not imply $C=0$
without finite generation.

This example concerns a particular lift of the identity
modulo the radical. It does not rule out the existence
of another lift that is an isomorphism.
\end{example}

\section{Kaplansky's Theorem for Supermodules}
\label{sec:kaplansky}

Throughout this section, $A=A_0\oplus A_1$ denotes a unital super $K$-algebra with $A\neq 0$, and we work in the category $\mathcal C:=s\mathcal M_A$ of super left $A$-modules with even morphisms. When $A$ is graded local we write
\[
J:=J_{\mathrm{gr}}(A),\qquad D:=A/J,\qquad \bar M:=M/JM.
\]
By Sections~\ref{sec:maximal_left_ideals} and~\ref{sec:left_local}, $A_0$ is then a local ring and $D$ is a division superalgebra. No supercommutativity is assumed. The parity shift $\Pi$ preserves the left $A$-action, as in Section~\ref{sec:free}. For sets $I$ and $L$, $A^{(I)}$ and $(\Pi A)^{(L)}$ denote direct sums; a homogeneous basis of type $(\lvert I\rvert,\lvert L\rvert)$ has $\lvert I\rvert$ even and $\lvert L\rvert$ odd elements.

\subsection{The finitely generated case}

\begin{theorem}[Kaplansky, finitely generated case]\label{thm:kaplansky_fg}
Let $A$ be graded local and let $P$ be a finitely generated projective super left $A$-module. Then $P$ is superfree. More precisely, if a homogeneous basis of $\bar P=P/JP$ has $m$ even and $n$ odd elements, then any choice of homogeneous lifts of the same parities is a basis of $P$. In particular,
\[
P\cong A^m\oplus(\Pi A)^n.
\]
\end{theorem}

\begin{proof}
Choose a homogeneous basis of $\bar P$ and lift it to homogeneous elements of $P$. By Proposition~\ref{prop:local_free_cover}, these lifts determine an even epimorphism
\[
f\colon F:=A^m\oplus(\Pi A)^n\longrightarrow P
\]
whose reduction $\bar f\colon F/JF\to P/JP$ is an isomorphism. Since $P$ is projective, there is an even section $s\colon P\to F$ with $fs=1_P$. Put $N:=\ker f$. Then
\[
F=s(P)\oplus N,\qquad JF=Js(P)\oplus JN,
\]
because $J$ is a two-sided graded ideal. Hence
\[
F/JF\cong P/JP\oplus N/JN,
\]
and under this identification $\bar f$ is the first projection. Since $\bar f$ is an isomorphism, $N/JN=0$.

The even endomorphism $1_F-sf$ of $F$ has image $N$. Since $F$ is finitely generated, so is $N$: the images under $1_F-sf$ of a finite set of generators of $F$ generate $N$. As $JN=N$, the super Nakayama lemma (Theorem~\ref{thm:nakayama}) gives $N=0$. Thus $f$ is an isomorphism, and the images of the basis of $F$ form the announced basis of $P$. None of the arguments requires $A$ to be Noetherian.
\end{proof}

\subsection{Reduction to finitely generated summands}

The final example of Section~\ref{sec:nakayama} shows that Nakayama cannot be applied directly to an infinitely generated kernel. We therefore use the following classical decomposition result.

\begin{proposition}\label{prop:semiperfect_decomposition}
If $A_0$ is semiperfect, then every projective super left $A$-module is a direct sum of finitely generated projective super left $A$-modules.
\end{proposition}

\begin{proof}
Set
\[
G:=A\oplus\Pi A,\qquad E:=\operatorname{End}_{\mathcal C}(G),
\]
where $E$ is the ring of even endomorphisms of $G$ with composition as multiplication. Consider the functor
\[
H:=\operatorname{Hom}_{\mathcal C}(G,-)\colon \mathcal C\longrightarrow \mathrm{Mod}\text{-}E,
\]
where $\operatorname{Hom}_{\mathcal C}(G,M)$ is a right $E$-module via $h\cdot e:=h\circ e$. This convention avoids introducing the opposite ring in the functor.

Let $e_0,e_1\in E$ be the orthogonal idempotents projecting onto the two summands of $G$; then $e_0+e_1=1$ and
\[
e_0Ee_0\cong \operatorname{End}_{\mathcal C}(A)\cong A_0^{\mathrm{op}},
\qquad
e_1Ee_1\cong \operatorname{End}_{\mathcal C}(\Pi A)\cong A_0^{\mathrm{op}}.
\]
Indeed, an even endomorphism of $A$ is determined by the image of $1_A\in A_0$, and composition reverses multiplication; the same computation applies to $\Pi A$.

Recall that a unital ring is semiperfect if and only if its identity is a finite sum of orthogonal idempotents whose corner rings are local. If $A_0$ is semiperfect, then so is $A_0^{\mathrm{op}}$. Decomposing $e_i$ inside $e_iEe_i$ by this criterion, and using that for every resulting idempotent $p\le e_i$ one has
\[
pEp=p(e_iEe_i)p,
\]
we obtain a finite orthogonal idempotent decomposition of $1_E$ whose corner rings are local. Hence $E$ is semiperfect.

The object $G$ is finitely generated and projective, and it is a generator: every supermodule is a quotient of a direct sum of copies of $A$ and $\Pi A$, which are summands of $G$. Moreover,
\[
\operatorname{Hom}_{\mathcal C}(G,M)\cong M_0\oplus M_1
\]
as abelian groups, by evaluation on the two summands, so $H$ commutes with arbitrary direct sums. Thus $G$ is a finitely generated projective generator, and $H$ is a Morita equivalence between $\mathcal C$ and the category of right $E$-modules.

Let $P$ be projective in $\mathcal C$, and set
\[
M:=H(P),\qquad J:=J(E).
\]
Then $M$ is a projective right $E$-module.

Since $E$ is semiperfect, $E/J$ is semisimple
artinian, and each simple right $E$-module
has a finitely generated projective cover.
Choose representatives $S_1,\dots,S_t$ of
the simple right $E$-modules and finitely
generated projective modules $Q_1,\dots,Q_t$
such that
\[
Q_i/Q_iJ\cong S_i.
\]

The semisimple module $M/MJ$ admits a
decomposition
\[
M/MJ\cong
\bigoplus_{i=1}^{t}S_i^{(\kappa_i)}
\]
for suitable cardinals $\kappa_i$.
Define
\[
Q:=\bigoplus_{i=1}^{t}Q_i^{(\kappa_i)}.
\]
Then $Q$ is projective, and
\[
Q/QJ
\cong\bigoplus_{i=1}^{t}
       (Q_i/Q_iJ)^{(\kappa_i)}
\cong M/MJ.
\]
For projective right $E$-modules, the module
radical equals multiplication by $J(E)$.
Therefore P\v{r}\'ihoda's theorem
\cite{prihoda2007projective} yields
\[
M\cong Q.
\]

Let $P_i$ correspond to $Q_i$ under the
inverse Morita equivalence.
Since $Q_i$ is finitely generated projective,
it is a direct summand of $E^{n_i}$ for
some finite $n_i$.
As $E=H(G)$, the object $P_i$ is consequently
a direct summand of $G^{n_i}$.
Thus each $P_i$ is a finitely generated
projective supermodule.

The equivalence preserves arbitrary direct
sums, so
\[
P\cong
\bigoplus_{i=1}^{t}P_i^{(\kappa_i)}.
\]
This proves the required decomposition.
 
\end{proof}

\begin{theorem}[Kaplansky, general case]\label{thm:kaplansky_general}
Let $A$ be a graded local superalgebra and let $P$ be a super left $A$-module. Then $P$ is projective if and only if there exist sets $I$ and $L$ such that
\[
P\cong A^{(I)}\oplus(\Pi A)^{(L)}.
\]
\end{theorem}

\begin{proof}
If $P$ has the displayed form, it is superfree and hence projective by Proposition~\ref{prop:free_projective}. Conversely, suppose $P$ is projective. Since $A$ is graded local, $A_0$ is local by Theorem~\ref{thm:local_equivalences}, hence semiperfect. By Proposition~\ref{prop:semiperfect_decomposition},
\[
P\cong\bigoplus_{\lambda\in\Lambda}P_\lambda
\]
with each $P_\lambda$ finitely generated and projective. By Theorem~\ref{thm:kaplansky_fg}, each $P_\lambda$ is superfree:
\[
P_\lambda\cong A^{m_\lambda}\oplus(\Pi A)^{n_\lambda}
\]
with $m_\lambda,n_\lambda<\infty$. Taking the disjoint union of the corresponding finite sets yields sets $I,L$ with
\[
P\cong A^{(I)}\oplus(\Pi A)^{(L)}. \qedhere
\]
\end{proof}

\subsection{Superrank}

\begin{corollary}\label{cor:superrank}
Let $A$ be graded local and let $P\cong A^{(\kappa)}\oplus(\Pi A)^{(\lambda)}$ be superfree, with arbitrary cardinals $\kappa,\lambda$.
\begin{enumerate}
\item If $D_1=0$, then the pair $(\kappa,\lambda)$ is uniquely determined, and
\[
\kappa=\dim_{D_0}\bar P_0,\qquad \lambda=\dim_{D_0}\bar P_1.
\]
\item If $D_1\neq 0$, the complete invariant is the cardinal sum $\kappa+\lambda$. Two such superfree supermodules are isomorphic if and only if their total ranks coincide.
\end{enumerate}
\end{corollary}

\begin{proof}
(1) If $D_1=0$, then $D$ is concentrated in even degree and $\Pi D$ is concentrated in odd degree. Reducing a homogeneous basis modulo $J$ gives
\[
\bar P\cong D^{(\kappa)}\oplus(\Pi D)^{(\lambda)},
\]
whence $\bar P_0\cong D_0^{(\kappa)}$ and $\bar P_1\cong D_0^{(\lambda)}$, so $\kappa=\dim_{D_0}\bar P_0$ and $\lambda=\dim_{D_0}\bar P_1$.

(2) Suppose $D_1\neq 0$. By Proposition~\ref{prop:residue_parity}, there is an invertible odd element $v\in D$. Then $D_1=D_0v$, and right multiplication by $v$ gives an even isomorphism $D\cong\Pi D$ of super left $D$-modules. By Lemma~\ref{lem:lifting_units}, $v$ lifts to an invertible odd element $u\in A$, and right multiplication by $u$ gives an even isomorphism $A\cong\Pi A$. Hence every superfree module of type $(\kappa,\lambda)$ is isomorphic to $A^{(\kappa+\lambda)}$, so $\kappa+\lambda$ determines the isomorphism class.

For necessity, reducing modulo $J$ gives
\[
\bar P\cong D^{(\kappa)}\oplus(\Pi D)^{(\lambda)}.
\]
Both $D$ and $\Pi D$ contribute one $D_0$-dimension to the even part of $\bar P$: $D_0$ has dimension $1$, and $(\Pi D)_0=D_1=D_0v$ also has dimension $1$. Therefore
\[
\dim_{D_0}\bar P_0=\kappa+\lambda,
\]
so two superfree supermodules with isomorphic reductions must have equal total ranks.
\end{proof}

\begin{example}\label{ex:superrank_cases}
(1) Let $A=\Lambda_K(\theta_1,\theta_2)$ be the exterior algebra on two odd generators over a field of characteristic zero. Its even part $A_0=K\oplus K\theta_1\theta_2$ is local with maximal ideal $K\theta_1\theta_2$, and by Corollary~\ref{cor:supercommutative_local},
\[
J_{\mathrm{gr}}(A)=K\theta_1\theta_2\oplus A_1,\qquad D=A/J_{\mathrm{gr}}(A)\cong K
\]
is concentrated in even degree. Hence $A$ and $\Pi A$ have distinct types and the pair $(m,n)$ is determined by the reductions.

(2) Let $A=K[u]/(u^2-1)$ with $u$ odd and $\operatorname{char}K\neq 2$. Then $J_{\mathrm{gr}}(A)=0$, and $u$ is an invertible odd element. The regular supermodule $A$ has an even basis $\{1\}$ and an odd basis $\{u\}$, illustrating that the two types are interchangeable.
\end{example}

The assertion of Theorem~\ref{thm:kaplansky_fg} that \emph{any} lift of a homogeneous basis of the reduction is a basis fails in infinite rank, even for free modules. Let $R=K[t]_{(t)}$ with trivial grading and put
\[
F=\bigoplus_{i\ge 0}R e_i.
\]
The vectors $x_i:=e_i-te_{i+1}$ reduce to the standard basis of $F/tF$. However, they do not generate $F$: if $e_0$ were a finite combination $\sum_{i=0}^n r_i x_i$, comparison of coefficients in the basis $\{e_i\}$ would give $r_0=1$, $r_1=t,\dots,r_n=t^n$, and then $-tr_n=0$, i.e. $t^{n+1}=0$, which is impossible. Thus Theorem~\ref{thm:kaplansky_general} asserts the existence of a basis, not that every lift of a residual basis is one.

\subsection{Historical remarks and a closing equivalence}

The decomposition in
Proposition~\ref{prop:semiperfect_decomposition}
is obtained from the existence of finitely
generated projective covers of simple modules
over semiperfect rings, together with
P\v{r}\'ihoda's theorem that projective modules
are determined by their radical factors
\cite{prihoda2007projective}.

\begin{corollary}\label{cor:semiperfect_equivalence}
Assume $A_0$ is semiperfect. Then the following are equivalent:
\begin{enumerate}
\item Every finitely generated projective super left $A$-module is superfree.
\item Every projective super left $A$-module is superfree.
\end{enumerate}
\end{corollary}

\begin{proof}
The implication $(2)\Rightarrow(1)$ is immediate. If $(1)$ holds and $P$ is projective, Proposition~\ref{prop:semiperfect_decomposition} writes $P\cong\bigoplus_\lambda P_\lambda$ with each $P_\lambda$ finitely generated projective. By $(1)$, each $P_\lambda$ is superfree, and a direct sum of superfree modules is superfree. Hence $P$ is superfree.
\end{proof}

The next section will address what happens when $A_0$ is no longer semiperfect; there one must separate the problem of decomposing projective modules from the problem of recognizing which of their summands are superfree.

\section{Projective-Free Superalgebras Beyond the Local Case}
\label{sec:beyond_local}

In Section~\ref{sec:kaplansky} we proved that, over a graded local superalgebra, every projective supermodule is superfree. The present section addresses the natural question that arises from this result: for which non-graded-local superalgebras is every projective supermodule still superfree? The main result is a connectivity criterion for the class of quadratic superalgebras $A_f=R[u]/(u^2-f)$ over a commutative semilocal ring $R$, together with an intrinsic formulation for superalgebras whose odd part is projective over the even part.

Throughout, $A=A_0\oplus A_1$ denotes a unital super $K$-algebra with $A\neq 0$; we set $R:=A_0$ and work in the category $\mathcal C:=s\mathcal M_A$ of super left $A$-modules with even morphisms. The parity shift $\Pi$ preserves the left $A$-action. Recall that a supermodule is \emph{superfree} if it is isomorphic to $A^{(I)}\oplus(\Pi A)^{(L)}$ for sets $I,L$; when these sets are finite we write $A^m\oplus(\Pi A)^n$.

\subsection{The two properties and the ideal $U$}

We distinguish the following conditions on $A$:
\begin{itemize}[leftmargin=*]
\item[(F)] Every finitely generated projective super left $A$-module is superfree.
\item[(G)] Every projective super left $A$-module is superfree.
\end{itemize}
Clearly (G) implies (F). For a finitely generated superfree module, $I$ and $L$ in the definition above may be taken finite.

Set $B:=A_1^2\subseteq R$, the ideal of $R$ consisting of finite sums of products of two odd elements, and let
\[
U:=B\oplus A_1
\]
be the two-sided graded ideal of $A$ generated by $A_1$. Then $A/U\cong R/B=:S$ is concentrated in even degree.

\begin{lemma}\label{lem:quotient_by_U_projective}
If $P$ is a graded projective super left $A$-module, then $P/UP$ is a graded projective supermodule over $S=R/B$, and consequently both $(P/UP)_0$ and $(P/UP)_1$ are projective ordinary $S$-modules.
\end{lemma}

\begin{proof}
Since $P$ is a direct summand of a superfree $A$-module (Proposition~\ref{prop:proj_characterizations}), and reduction modulo $U$ preserves splittings and direct sums, $P/UP$ is a direct summand of a free $S$-supermodule. Hence $P/UP$ is projective in $s\mathcal M_S$. Because $S$ is concentrated in even degree, the category $s\mathcal M_S$ is the category of ordinary graded $S$-modules with even morphisms, and the two components $(P/UP)_0$ and $(P/UP)_1$ are projective $S$-modules.
\end{proof}

\subsection{The semiperfect case}

\begin{proposition}\label{prop:semiperfect_equivalence}
Let $R=A_0$ be semiperfect. Then the following conditions are equivalent:
\begin{enumerate}
\item[(a)] (F) holds.
\item[(b)] (G) holds.
\item[(c)] $R$ is local.
\end{enumerate}
\end{proposition}

\begin{proof}
The implication (c)$\Rightarrow$(b) is Theorem~\ref{thm:kaplansky_general}, and (b)$\Rightarrow$(a) is immediate. It remains to prove (a)$\Rightarrow$(c).

Assume (F). Since $R$ is semiperfect, its identity decomposes as a finite sum of orthogonal idempotents whose corner rings are local. If $R$ is not local, there is a nontrivial idempotent $e\in R$ with $e\neq 0,1$ such that $eRe$ is local. Since $e$ is even, $Ae$ is a graded direct summand of $A$, and
\[
\operatorname{End}_{\mathcal C}(Ae)\cong (eRe)^{\mathrm{op}},
\]
because an even $A$-linear endomorphism $h$ of $Ae$
is determined by $h(e)$. Since $h$ preserves parity,
\[
h(e)\in(Ae)_0=Re.
\]
Furthermore,
\[
h(e)=h(e^2)=e\,h(e),
\]
so $h(e)\in eRe$.

Conversely, every $x\in eRe$ defines an even
$A$-linear endomorphism
\[
h_x:Ae\longrightarrow Ae,\qquad h_x(ae)=ax.
\]
This is well defined because $x=ex$. Composition
satisfies $h_x\circ h_y=h_{yx}$, yielding the displayed
isomorphism with the opposite ring.

Since $eRe$ is local, its opposite ring is also local.
In particular, $\operatorname{End}_{\mathcal C}(Ae)$
has no nontrivial idempotents, so $Ae$ is indecomposable
in $\mathcal C$.

By (F), $Ae$ is superfree. Since $Ae\neq 0$ is indecomposable, it must be isomorphic to $A$ or to $\Pi A$. In both cases its ring of even endomorphisms is isomorphic to $R^{\mathrm{op}}$. Comparing with $\operatorname{End}_{\mathcal C}(Ae)\cong(eRe)^{\mathrm{op}}$ gives $R\cong eRe$, so $R$ is local, a contradiction. Hence $R$ is local.
\end{proof}

Proposition~\ref{prop:semiperfect_equivalence} shows that, within the class of semiperfect even parts, graded locality is the only source of the projective-free property. To obtain genuinely non-local examples, one must therefore pass beyond semiperfect rings. In the commutative case, the natural enlargement is the class of semilocal rings, namely those with finitely many maximal ideals.

\subsection{Isomorphism of projectives via their radical quotients}

Let $J:=J_{\mathrm{gr}}(A)$. We now show that, for projective supermodules of arbitrary generation, isomorphism can be tested modulo $J$.

\begin{theorem}\label{thm:isomorphism_mod_J}
Let $A$ be a unital superalgebra, put
$J:=J_{\mathrm{gr}}(A)$, and let $P,Q$ be projective
super left $A$-modules, with no finite generation
assumptions. Then
\[
P\cong Q
\quad\Longleftrightarrow\quad
P/JP\cong Q/JQ,
\]
where all isomorphisms preserve parity.

Moreover, every even isomorphism
\[
\bar\varphi:P/JP\xrightarrow{\sim}Q/JQ
\]
admits an even isomorphism
\[
\varphi:P\xrightarrow{\sim}Q
\]
whose reduction modulo $J$ is $\bar\varphi$.
\end{theorem}

\begin{proof}
Write $\mathcal C=s\mathcal M_A$, and denote by
$\operatorname{rad}_{\mathcal C}(M)$ the intersection
of the maximal graded submodules of a supermodule $M$.
Equivalently, this is the intersection of the kernels
of all even morphisms from $M$ to simple graded modules.

We first prove that
\[
\operatorname{rad}_{\mathcal C}(P)=JP
\]
for every projective object $P$ of $\mathcal C$.

By Lemma~\ref{lem:simple_annihilated}, $J$ annihilates
every simple graded module. Thus every even morphism
from $P$ to a simple graded module vanishes on $JP$,
and consequently
\[
JP\subseteq\operatorname{rad}_{\mathcal C}(P).
\]

For the reverse inclusion, choose a supermodule $P'$
such that
\[
F=P\oplus P'
\]
is superfree. Since $J$ is a two-sided graded ideal,
\[
JF=JP\oplus JP'.
\]
Let $x\in P\setminus JP$. Viewed as an element of $F$,
we have $x\notin JF$.

Write $F$ as a direct sum of copies of $A$ and $\Pi A$.
Some coordinate of $x$, viewed in the underlying
module $A$, lies outside $J$. Therefore there is a
maximal graded left ideal $M$ of $A$ that does not
contain this coordinate.

Project onto the corresponding summand of $F$ and
then take the quotient by $M$. This gives an even
morphism
\[
F\longrightarrow A/M
\qquad\text{or}\qquad
F\longrightarrow\Pi(A/M),
\]
according to whether that summand is $A$ or $\Pi A$.
Its target is simple in $\mathcal C$, and the image
of $x$ is nonzero. Restricting this morphism to $P$
shows that
\[
x\notin\operatorname{rad}_{\mathcal C}(P).
\]
Hence $\operatorname{rad}_{\mathcal C}(P)=JP$.

Now set
\[
G:=A\oplus\Pi A,\qquad
E:=\operatorname{End}_{\mathcal C}(G).
\]
As established in Section~\ref{sec:kaplansky}, the functor
\[
H:=\operatorname{Hom}_{\mathcal C}(G,-):
\mathcal C\longrightarrow\mathrm{Mod}\text{-}E
\]
is an equivalence. This equivalence is exact, preserves
projective objects, and identifies subobject lattices
and their maximal elements. It therefore preserves
module radicals.

For a projective right $E$-module $T$, the ordinary
module radical satisfies
\[
\operatorname{rad}(T)=TJ(E).
\]
Indeed, $J(E)$ annihilates all simple right $E$-modules,
giving one inclusion; the reverse inclusion follows
by writing $T$ as a direct summand of a free module
and separating a coordinate outside $J(E)$ by a
maximal right ideal, as above.

Consequently, we have natural identifications
\[
H(P/JP)\cong H(P)/H(P)J(E),
\qquad
H(Q/JQ)\cong H(Q)/H(Q)J(E).
\]

Let $\bar\varphi:P/JP\to Q/JQ$ be an even isomorphism.
Applying $H$ and using these identifications gives
an isomorphism
\[
\overline{\psi}:
H(P)/H(P)J(E)
\xrightarrow{\sim}
H(Q)/H(Q)J(E).
\]
By Příhoda's lifting theorem
\cite[Theorem~2.3]{prihoda2007projective},
there exists an isomorphism
\[
\psi:H(P)\xrightarrow{\sim}H(Q)
\]
lifting $\overline{\psi}$.

Since $H$ is fully faithful and reflects isomorphisms,
$\psi=H(\varphi)$ for a unique even isomorphism
$\varphi:P\to Q$. Naturality of the quotient
identifications and faithfulness of $H$ imply
\[
q_Q\varphi=\bar\varphi q_P,
\]
where $q_P:P\to P/JP$ and $q_Q:Q\to Q/JQ$
are the canonical projections. Thus $\varphi$
lifts the prescribed isomorphism $\bar\varphi$.

Conversely, an even isomorphism $P\to Q$ maps $JP$
onto $JQ$ and therefore induces an even isomorphism
$P/JP\to Q/JQ$.
\end{proof}

The lifting assertion in
Theorem~\ref{thm:isomorphism_mod_J} is existential:
a prescribed isomorphism of radical quotients admits
a lift that is an isomorphism. It does not assert
that every lift is an isomorphism. As
Example~\ref{rem:infinite_lifting} shows, a particular
lift may fail to be surjective in infinite rank.

\subsection{A first criterion without locality}

\begin{proposition}\label{prop:criterion_B_in_J}
Let $R=A_0$, $B=A_1^2$, and $U=B\oplus A_1$.
Assume that $B\subseteq J(R)$, and put
\[
J:=J_{\mathrm{gr}}(A),\qquad S:=R/B.
\]
Then $U\subseteq J$. Moreover, for every projective
super left $A$-module $P$, the following are equivalent:
\begin{enumerate}
\item $P$ is superfree.
\item Both $(P/UP)_0$ and $(P/UP)_1$ are free
      ordinary $S$-modules.
\end{enumerate}
\end{proposition}

\begin{proof}
By Proposition~\ref{prop:J_gr_formula},
\[
J=J(R)\oplus J(R)^\sharp,
\qquad
J(R)^\sharp
=
\{x\in A_1:A_1x\subseteq J(R)\}.
\]
Since $A_1^2\subseteq J(R)$, every $x\in A_1$
belongs to $J(R)^\sharp$. Thus
\[
J=J(R)\oplus A_1,
\]
and consequently $U=B\oplus A_1\subseteq J$.

Suppose first that
\[
P\cong A^{(I)}\oplus(\Pi A)^{(L)}
\]
for some sets $I,L$. Since $A/U\cong S$ is concentrated
in even degree, reduction modulo $U$ gives
\[
P/UP\cong S^{(I)}\oplus(\Pi S)^{(L)}.
\]
Therefore its even and odd components are free
$S$-modules.

Conversely, suppose that there are sets $I,L$ such that
\[
(P/UP)_0\cong S^{(I)},
\qquad
(P/UP)_1\cong S^{(L)}.
\]
Set
\[
F:=A^{(I)}\oplus(\Pi A)^{(L)}.
\]
These isomorphisms determine an even isomorphism
of $A/U$-supermodules
\[
\alpha:F/UF\xrightarrow{\sim}P/UP.
\]

Since $U\subseteq J$, the ideal $J/U$ acts on both
quotients. By $A/U$-linearity,
\[
\alpha\bigl((J/U)(F/UF)\bigr)
=
(J/U)(P/UP).
\]
Hence $\alpha$ induces an even isomorphism
\[
\frac{F/UF}{(J/U)(F/UF)}
\xrightarrow{\sim}
\frac{P/UP}{(J/U)(P/UP)}.
\]
The two sides identify naturally with $F/JF$ and
$P/JP$, respectively. Thus
\[
F/JF\cong P/JP.
\]

Both $F$ and $P$ are projective, so
Theorem~\ref{thm:isomorphism_mod_J} yields $F\cong P$.
Therefore $P$ is superfree.
\end{proof}

\begin{corollary}\label{cor:A1_sq_zero}
Assume that $A_1^2=0$, and put $R=A_0$.
Then the following equivalences hold:
\begin{enumerate}
\item Every finitely generated projective super left
      $A$-module is superfree if and only if every
      finitely generated projective left $R$-module
      is free.
\item Every projective super left $A$-module is
      superfree if and only if every projective
      left $R$-module is free.
\end{enumerate}
\end{corollary}

\begin{proof}
Here $B=0$, $U=A_1$, and $A/U\cong R$.
In particular, Proposition~\ref{prop:criterion_B_in_J}
applies.

Suppose first that every projective left $R$-module
is free. Let $P$ be a projective super left $A$-module.
By Lemma~\ref{lem:quotient_by_U_projective}, both
\[
(P/UP)_0
\quad\text{and}\quad
(P/UP)_1
\]
are projective $R$-modules, hence free. Therefore
Proposition~\ref{prop:criterion_B_in_J} shows that
$P$ is superfree.

The same argument applies to the finitely generated
case. Indeed, if $P$ is finitely generated, then
$P/UP$ is finitely generated over $A/U=R$, and both
of its homogeneous components are finitely generated
$R$-modules.

Conversely, suppose that every projective super left
$A$-module is superfree. Let $T$ be a projective
left $R$-module, regarded as concentrated in even degree,
and form
\[
P:=A\otimes_R T.
\]
The grading is given by
\[
P_i=A_i\otimes_R T,\qquad i=0,1.
\]
Since $T$ is a direct summand of a free $R$-module,
$P$ is a graded direct summand of a superfree
$A$-module. Hence $P$ is projective and, by hypothesis,
superfree.

Reduction modulo $U$ gives
\[
P/UP
\cong
(A/U)\otimes_R T
\cong
R\otimes_R T
\cong T,
\]
concentrated in even degree. Since the even component
of the reduction of a superfree $A$-module is free
over $R$, it follows that $T$ is free.

Finally, if $T$ is finitely generated, then
$A\otimes_R T$ is finitely generated over $A$.
Thus the same argument proves the converse in
the finitely generated case as well.
\end{proof}

\subsection{Quadratic superalgebras}

Let $R$ be a commutative, unital, nonzero, semilocal $K$-algebra. For $f\in R$, define the quadratic superalgebra
\[
A_f:=R[u]/(u^2-f),\qquad |u|=1,\qquad (A_f)_0=R,\quad (A_f)_1=Ru,
\]
where $u$ commutes with $R$. The underlying ring is commutative. In characteristic different from $2$, if $f\neq 0$, $A_f$ is not supercommutative: supercommutativity would force $u^2=-u^2$, hence $2f=0$. The argument below allows zero divisors in $R$ and does not require $f\in J(R)$.

\begin{theorem}\label{thm:quadratic_criterion}
Let $R$ be a commutative, unital, nonzero, semilocal $K$-algebra and let $f\in R$. For the superalgebra $A_f$, the following conditions are equivalent:
\begin{enumerate}
\item[(i)] Every finitely generated projective super left $A_f$-module is superfree.
\item[(ii)] Every projective super left $A_f$-module is superfree.
\item[(iii)] $\operatorname{Spec}(R)$ is connected, and $V(f)$ is either empty or connected.
\end{enumerate}
Here $V(f)=\operatorname{Spec}(R/(f))$ viewed inside $\operatorname{Spec}(R)$, and connectivity refers to the Zariski topology.
\end{theorem}

\begin{proof}
The implication (ii)$\Rightarrow$(i) is immediate. We prove (i)$\Rightarrow$(iii) and (iii)$\Rightarrow$(ii).

\emph{Proof of (i)$\Rightarrow$(iii): disconnected $\operatorname{Spec}(R)$.}
Suppose $R$ has a nontrivial idempotent $e\neq 0,1$. Then $A_f e$ is a nonzero graded direct summand of $A_f$, annihilated by $1-e\neq 0$. A nonzero superfree module is faithful: if $A_f^{(I)}\oplus(\Pi A_f)^{(L)}\neq 0$ and $a\in A_f$ annihilates it, then $a$ annihilates at least one copy of $A_f$ or $\Pi A_f$, hence $a=0$. Therefore $A_f e$ is projective (a direct summand of $A_f$) but not superfree, contradicting (i). Hence $R$ has no nontrivial idempotents, i.e., $\operatorname{Spec}(R)$ is connected.

\emph{Proof of (i)$\Rightarrow$(iii): disconnected $V(f)$.}
Suppose now that $S:=R/(f)$ has a nontrivial idempotent $\varepsilon\neq 0,1$. Choose $a\in R$ lifting $\varepsilon$ and $b\in R$ with $a-a^2=fb$. Consider the even endomorphism $T$ of $F:=A_f\oplus\Pi A_f$ given in block form by
\[
T=\begin{pmatrix} a & u \\ bu & 1-a \end{pmatrix},
\]
where the diagonal entries are even and the off-diagonal entries are odd, as required for a morphism of the graded module $A_f\oplus\Pi A_f$ (the odd endomorphisms of $A_f$ are multiplication by odd elements, i.e., by elements of $Ru$). We verify that $T^2=T$:
 
\[
T^2
=
\begin{pmatrix}
a^2+fb & au+u(1-a) \\
bua+(1-a)bu & fb+(1-a)^2
\end{pmatrix}
=
\begin{pmatrix}
a & u \\
bu & 1-a
\end{pmatrix}
=T,
\]
 
Using $a^2+fb=a$ and $(1-a)^2+fb=1-a$ (the latter from $a-a^2=fb$), together with $au+u(1-a)=u$ and $bua+(1-a)bu=bu$, we obtain $T^2=T$.

Let $P:=\operatorname{Im}(T)\subseteq F$. Since $T$ is an idempotent even endomorphism of the projective module $F$, the module $P$ is a graded direct summand of $F$; hence $P$ is finitely generated and projective. We compute $P/uP$. The quotient $A_f/(u)$ is isomorphic to $S=R/(f)$, concentrated in even degree (since setting $u=0$ forces $f=0$). Reducing the splitting $F=P\oplus\ker T$ modulo $u$ gives
\[
P/uP\cong S\varepsilon\oplus \Pi(S(1-\varepsilon)),
\]
because modulo $u$ the matrix $T$ becomes the diagonal matrix $\operatorname{diag}(\bar a,1-\bar a)=\operatorname{diag}(\varepsilon,1-\varepsilon)$. The even component $S\varepsilon$ is a nonzero $S$-module with nontrivial annihilator (annihilated by $1-\varepsilon\neq 0$ in $S$), so it cannot be free over $S$. Since a superfree $A_f$-module has free components after reduction modulo $u$ (indeed, $A_f/uA_f\cong S$ and $\Pi A_f/u\Pi A_f\cong\Pi S$), $P$ cannot be superfree. This contradicts (i).

We conclude that $V(f)$ is either empty or connected. Together with the connectivity of $\operatorname{Spec}(R)$, this proves (iii).

\emph{Proof of (iii)$\Rightarrow$(ii): residual data.}
Assume (iii) and let $P$ be a graded projective super left $A_f$-module. We first record the residual structure of $A_f$. For each maximal ideal $\mathfrak m$ of $R$, let $k_{\mathfrak m}:=R/\mathfrak m$ and let $f_{\mathfrak m}$ be the image of $f$ in $k_{\mathfrak m}$. Define the division superalgebra $D_{\mathfrak m}$ by
\[
D_{\mathfrak m}:=
\begin{cases}
k_{\mathfrak m} \text{ in even degree, } u\mapsto 0, & \text{if } f\in\mathfrak m, \\[2mm]
k_{\mathfrak m}[u]/(u^2-f_{\mathfrak m}),\ u \text{ odd and invertible}, & \text{if } f\notin\mathfrak m.
\end{cases}
\]
In the second case $u^{-1}=u/f_{\mathfrak m}$. The kernel of $A_f\to D_{\mathfrak m}$ is $\mathfrak m\oplus Ru$ if $f\in\mathfrak m$, and $\mathfrak m\oplus\mathfrak m u$ if $f\notin\mathfrak m$; these are precisely the maximal graded ideals of $A_f$, by Theorem~\ref{thm:correspondence}. They are two-sided and pairwise comaximal. The Chinese remainder theorem gives
\[
A_f/J_{\mathrm{gr}}(A_f)\cong\prod_{\mathfrak m}D_{\mathfrak m},
\]
a finite product because $R$ is semilocal. By Theorem~\ref{thm:isomorphism_mod_J}, to show that two projective $A_f$-modules are isomorphic it suffices to compare their reductions $P(\mathfrak m):=D_{\mathfrak m}\otimes_{A_f}P$ for all $\mathfrak m$.

Now $P$ is a direct summand of a superfree module, so each homogeneous component $P_0,P_1$ is a projective $R$-module: indeed, $P_0$ and $P_1$ are direct summands of direct sums of copies of $R$, and similarly for $P_1$. Since $R$ is commutative, semilocal and $\operatorname{Spec}(R)$ is connected, the theorem of Hinohara \cite{hinohara1962projective,hinohara1963weakly} implies that every projective $R$-module (without finite generation) is free. Let $r$ be the rank of $P_0$ over $R$ (a cardinal, possibly infinite).

\emph{Case $V(f)\neq\varnothing$.} Set $S:=R/(f)$, which is semilocal with connected spectrum (by hypothesis). Let $X:=(P/uP)_0$ and $Y:=(P/uP)_1$. By Lemma~\ref{lem:quotient_by_U_projective}, $X$ and $Y$ are projective $S$-modules, hence free by Hinohara. Let $\kappa,\lambda$ be their respective ranks as cardinal numbers. Form
\[
F:=A_f^{(\kappa)}\oplus(\Pi A_f)^{(\lambda)}.
\]
We claim $P\cong F$. For each maximal $\mathfrak m$ containing $f$, we have $D_{\mathfrak m}=k_{\mathfrak m}$ in even degree, and $P(\mathfrak m)$ is obtained from $X\oplus\Pi Y$ by scalar extension from $S$ to $k_{\mathfrak m}$: indeed, $P/uP\cong X\oplus \Pi Y$, and $u$ acts as zero on the reduction at $\mathfrak m$. Thus $P(\mathfrak m)$ and $F(\mathfrak m)$ have the same type $(\kappa,\lambda)$.

We justify $r=\kappa+\lambda$. Fix one such $\mathfrak m$ containing $f$ and localize $R$ away from $\mathfrak m$; the even part of $(A_f)_{\mathfrak m}$ is the local ring $R_{\mathfrak m}$. By the graded-local case (Theorem~\ref{thm:kaplansky_general}), $P_{\mathfrak m}$ admits a homogeneous basis. Since $f\in\mathfrak m$, the residual quotient of $(A_f)_{\mathfrak m}$ is concentrated in even degree, so the basis has a definite type, which must be $(\kappa,\lambda)$ as the reduction modulo $\mathfrak m$ shows. Since each copy of $(A_f)_{\mathfrak m}$ or $\Pi(A_f)_{\mathfrak m}$ contributes rank $1$ to the even part over $R_{\mathfrak m}$, we get $r=\kappa+\lambda$. This is an equality of cardinals and does not require cancellation.

For maximal ideals $\mathfrak m$ not containing $f$, we have $f\notin\mathfrak m$, so $P(\mathfrak m)=P/\mathfrak m P$ is a module over $D_{\mathfrak m}=k_{\mathfrak m}[u]/(u^2-f_{\mathfrak m})$ with $u$ invertible. The even part $(P(\mathfrak m))_0$ is a $k_{\mathfrak m}$-vector space of dimension $r$, and multiplication by $u$ gives an isomorphism between the even and odd parts. A $k_{\mathfrak m}$-basis of the even part is then a homogeneous basis of $P(\mathfrak m)$ over $D_{\mathfrak m}$. The same computation for $F(\mathfrak m)$ gives dimension $\kappa+\lambda=r$ in the even part, so $P(\mathfrak m)\cong F(\mathfrak m)$ at these $\mathfrak m$ as well.

Since $P(\mathfrak m)\cong F(\mathfrak m)$ for every maximal ideal $\mathfrak m$, and $A_f/J_{\mathrm{gr}}(A_f)\cong\prod_{\mathfrak m}D_{\mathfrak m}$, we obtain $P/JP\cong F/JF$. By Theorem~\ref{thm:isomorphism_mod_J}, $P\cong F$. Thus $P$ is superfree.

\emph{Case $V(f)=\varnothing$.} Now $f$ is a unit in $R$, so every maximal ideal is of the second type, with $D_{\mathfrak m}$ containing an invertible odd element. Since $P_0\cong R^{(r)}$, we take $F:=A_f^{(r)}$ and repeat the argument on the even components: at every $\mathfrak m$, multiplication by $u$ identifies the even part with the odd part, so $P(\mathfrak m)$ has homogeneous basis of type $(r,0)$, and the same holds for $F$. Hence $P/JP\cong F/JF$, and $P\cong F$.

This proves (iii)$\Rightarrow$(ii). The implication (ii)$\Rightarrow$(i) is immediate, completing the proof.
\end{proof}

\subsection{Two superalgebras with the same even part}

The following example shows that, within the family $A_f$, the connectivity of $\operatorname{Spec}(R)$ alone is not sufficient: the connectivity of $V(f)$ is essential, and cannot be detected merely by counting how many maximal ideals contain $f$.

\begin{example}\label{ex:two_superalgebras}
Let $K$ be a field and let $\mathfrak m_0=(t,y)$ and $\mathfrak m_1=(t-1,y)$ in $K[t,y]$. Set
\[
T:=K[t,y]\setminus(\mathfrak m_0\cup\mathfrak m_1),\qquad R:=T^{-1}K[t,y].
\]
Then $R$ is a semilocal domain with exactly two maximal ideals, the extensions of $\mathfrak m_0$ and $\mathfrak m_1$. Indeed, a prime disjoint from $T$ is contained in $\mathfrak m_0\cup\mathfrak m_1$, and by prime avoidance it is contained in one of them. In particular, $\operatorname{Spec}(R)$ is connected and $R$ is not local.

\emph{A positive example.} Take $f=y$. Then $R/(y)$ is a nonzero localization of $K[t]$, hence a domain. Therefore $V(f)$ is connected, and Theorem~\ref{thm:quadratic_criterion} shows that $A_y$ satisfies (G). This is a superalgebra that is not graded local and over which every projective supermodule is superfree.

\emph{A negative example.} Take $f=t(t-1)$. By the Chinese remainder theorem,
\[
R/(t(t-1))\cong R/(t)\times R/(t-1),
\]
with both factors nonzero, so the class of $t$ is a nontrivial idempotent. In the proof of Theorem~\ref{thm:quadratic_criterion} we may take $a=t$ and $b=-1$, obtaining the even idempotent endomorphism
\[
(x,z)\longmapsto (tx+uz,\,-ux+(1-t)z)
\]
of $A_f\oplus\Pi A_f$, whose image $P$ is finitely generated projective but not superfree. At the two maximal ideals $\mathfrak m_0,\mathfrak m_1$, the element $u$ maps to zero and $t$ maps to $0$ and $1$ respectively; the idempotent matrix becomes $\operatorname{diag}(0,1)$ and $\operatorname{diag}(1,0)$. Hence $P(\mathfrak m_0)$ has type $(0,1)$ while $P(\mathfrak m_1)$ has type $(1,0)$. A global homogeneous basis would have the same number of even and odd generators after reduction at both maximal ideals, so $P$ is not superfree.

The two superalgebras $A_y$ and $A_{t(t-1)}$ have the same even part $R$ and the same pair of maximal ideals containing $f$; the property that distinguishes them is the connectivity of $V(f)$.
\end{example}

\subsection{An intrinsic formulation}

\begin{corollary}\label{cor:intrinsic}
Let $A$ be a unital super $K$-algebra whose even part $R=A_0$ is central in $A$, commutative, and semilocal. Assume that $A_1$ is projective as an $R$-module. Then properties (F) and (G) for $A$ are equivalent to: $\operatorname{Spec}(R)$ is connected, and $\operatorname{Spec}(R/A_1^2)$ is either empty or connected.
\end{corollary}

\begin{proof}
If $\operatorname{Spec}(R)$ is disconnected, then $R$ has a nontrivial idempotent $e$. Since $R$ is central, $e$ is central in $A$, so $Ae$ is a nonzero graded direct summand of $A$, annihilated by $1-e\neq 0$. As in the proof of Theorem~\ref{thm:quadratic_criterion}, a nonzero superfree module is faithful, so $Ae$ is projective but not superfree; hence (F) fails.

Suppose now that $\operatorname{Spec}(R)$ is connected. Since $A_1$ is projective over $R$ and $R$ is commutative, semilocal with connected spectrum, Hinohara's theorem \cite{hinohara1962projective,hinohara1963weakly} shows that $A_1$ is free over $R$. We distinguish three cases according to the rank.

\emph{Rank zero:}
If $A_1=0$, then $A=R$ is concentrated in even degree.
A super left $A$-module is a pair of ordinary $R$-modules,
one in each parity, and it is projective precisely when
both components are projective over $R$.

By Hinohara's results
\cite{hinohara1962projective,hinohara1963weakly},
every projective module over a commutative
semilocal ring is a direct sum of finitely
generated projective modules.
Since $\operatorname{Spec}(R)$ is connected,
each finitely generated projective $R$-module
has constant rank.
A finitely generated projective module of
constant rank over a commutative semilocal
ring is free.
Consequently, every projective $R$-module
is free, without a finite generation hypothesis.

Thus every projective supermodule is superfree,
so both properties (F) and (G) hold.
Moreover, $A_1^2=0$, and hence
\[
\operatorname{Spec}(R/A_1^2)
=\operatorname{Spec}(R)
\]
is connected, as required.

\emph{Rank one:} choose a free generator $u$ of $A_1$ over $R$. Since $R$ is central and $A=A_0\oplus A_1=R\oplus Ru$ is a graded algebra, we have $u^2=f\in R$ for some $f$, and $A\cong A_f$. Theorem~\ref{thm:quadratic_criterion} applies, and the condition $\operatorname{Spec}(R/A_1^2)$ connected or empty is precisely the condition on $V(f)$ (note $A_1^2=Rf$).

\emph{Rank at least two:}
Let $\mathcal B$ be an $R$-basis of $A_1$, with
$|\mathcal B|\geq2$. Choose arbitrary $x,y\in\mathcal B$,
allowing $x=y$, and choose $z\in\mathcal B$ with $z\neq x$.
Such a choice is possible even when $|\mathcal B|=2$;
in particular, $z$ is allowed to equal $y$.

Since products of odd elements lie in $R$, associativity
and centrality of $R$ give
\[
(xy)z=x(yz)=(yz)x.
\]
Equivalently,
\[
(xy)z-(yz)x=0.
\]
The elements $x$ and $z$ are distinct members of an
$R$-basis of $A_1$, and both coefficients belong to $R$.
Their linear independence therefore implies
\[
xy=0,\qquad yz=0.
\]
Since $x,y$ were arbitrary, every product of two basis
elements vanishes, including the squares. By
$R$-bilinearity of multiplication, it follows that
\[
A_1^2=0.
\]

Consequently,
\[
\operatorname{Spec}(R/A_1^2)=\operatorname{Spec}(R)
\]
is connected. Hinohara's theorem
\cite{hinohara1962projective,hinohara1963weakly} implies that every projective
$R$-module is free, and
Corollary~\ref{cor:A1_sq_zero} then shows that every
projective super left $A$-module is superfree.
Thus both (G) and (F) hold.
\end{proof}

The classification of projective supermodules when $V(f)$ has several connected components will be taken up in the next section. A precise question is which combinations of even and odd ranks over the different components can be realized simultaneously.

\subsection*{Acknowledgements and bibliographic note}

The decomposition results used in this section are classical. Příhoda's theorem \cite{prihoda2007projective} characterizes isomorphism of projective modules over arbitrary rings via their quotients by the Jacobson radical. Hinohara's theorem \cite{hinohara1962projective,hinohara1963weakly} establishes that every projective module over a commutative semilocal ring with connected spectrum is free, without finite generation hypotheses. For the strongly graded case, Dade's theorem (see \cite[Theorem~1.5.1]{hazrat2006graded}) allows one to treat the invertible case $f$ separately; in our family, $f$ invertible provides an odd unit. The quadratic criterion of Theorem~\ref{thm:quadratic_criterion} and its intrinsic formulation should be compared with the existing literature on projective modules over semilocal rings, formal matrix rings and Morita contexts, where equivalent formulations may appear under different terminology. In the quadratic case, the auxiliary ring of Section~\ref{sec:kaplansky} has diagonal entries in $R$ and off-diagonal entries in $Ru$; when two odd entries are multiplied, the factor $f$ appears. A preliminary literature review has not established bibliographic priority.

\section{Classification of Projective Supermodules over Quadratic Superalgebras}
\label{sec:classification}

In Section~\ref{sec:beyond_local} we determined when every projective supermodule over a quadratic superalgebra $A_f=R[u]/(u^2-f)$ is superfree. The present section treats the complementary situation: when $V(f)$ has several connected components, we classify projective supermodules by their residual parity ranks and show that all admissible rank data can be realized by explicit direct sums of rank-one projectives.

Throughout this section, $R$ is a commutative, unital, nonzero, semilocal $K$-algebra with $\operatorname{Spec}(R)$ connected, and $f\in R$. We set
\[
A:=A_f=R[u]/(u^2-f),\qquad A_0=R,\qquad A_1=Ru,
\]
with $u$ odd and commuting with $R$. We work with super left $A$-modules and even morphisms; the parity shift $\Pi$ exchanges the two homogeneous components and preserves the left $A$-action. Isomorphism classes are classes under even isomorphisms; we do not identify $P$ with $\Pi P$ in advance. We do not assume that $R$ is Noetherian, that $f$ is regular, or that $f\in J(R)$.

We first treat the case where $f$ is not invertible. The case of a unit is deferred to the end of the section.

\subsection{Residual parity ranks}

Let $S:=A/(u)\cong R/(f)$, and let $V(f)=\operatorname{Spec}(S)$. Since $S$ is semilocal and nonzero, it decomposes as a finite product of connected semilocal rings:
\[
S\cong S_1\times\cdots\times S_s,\qquad S_i=e_iS,\qquad \operatorname{Spec}(S_i)\cong C_i,
\]
where $C_1,\dots,C_s$ are the connected components of $V(f)$ and $e_1,\dots,e_s$ are orthogonal idempotents with $\sum_i e_i=1$. Here $s\ge 1$.

Indeed, each decomposition of a nonzero factor into two nonzero factors increases the number of factors, and each factor contributes at least one maximal ideal; since $S$ is semilocal, the process terminates in factors with no nontrivial idempotents, hence with connected spectrum. Notice that a single component $C_i$ may contain several maximal ideals.

For a graded projective super left $A$-module $P$, set
\[
X_i(P):=e_i(P/uP)_0,\qquad Y_i(P):=e_i(P/uP)_1,
\]
and denote by
\[
\kappa_i(P):=\operatorname{rk}_{S_i}X_i(P),\qquad
\lambda_i(P):=\operatorname{rk}_{S_i}Y_i(P),
\]
the ranks of these free $S_i$-modules, and by
\[
r(P):=\operatorname{rk}_R P_0
\]
the rank of the even component $P_0$ over $R$.

Here $uP$ is a graded submodule because $u$ is homogeneous and central in the underlying commutative algebra $A$. The idempotents $e_i\in S$ act on $P/uP$; they need not lift to idempotents of $R$.

If $P$ is a direct summand of a superfree $A$-module $F$, then $P_0$ is a direct summand of $F_0$, which is free over $R$. Reducing the splitting modulo $u$ shows that $P/uP$ is a direct summand of $F/uF$, so $X_i(P)$ and $Y_i(P)$ are projective over $S_i$. By Hinohara's theorem \cite{hinohara1962projective,hinohara1963weakly}, projective modules over the commutative semilocal connected rings $R$ and $S_i$ are free, even without finite generation. Hence the ranks above are well defined for arbitrary cardinals.

\begin{lemma}\label{lem:rank_sum}
For every $i\in\{1,\dots,s\}$,
\[
\kappa_i(P)+\lambda_i(P)=r(P).
\]
\end{lemma}

\begin{proof}
Choose a maximal ideal $\mathfrak m$ of $R$ containing $f$ and corresponding to a closed point of $C_i$. Localize at $\mathfrak m$. The even part $R_{\mathfrak m}$ of $A_{\mathfrak m}$ is local, so $A_{\mathfrak m}$ is graded local by Theorem~\ref{thm:local_equivalences}. Since $P_{\mathfrak m}$ is projective, Theorem~\ref{thm:kaplansky_general} shows that $P_{\mathfrak m}$ is superfree. Because $f\in\mathfrak m$, the residual superalgebra of $A_{\mathfrak m}$ is the field $k(\mathfrak m)=R/\mathfrak m$ concentrated in even degree. Reducing a homogeneous basis of $P_{\mathfrak m}$ modulo the maximal graded ideal gives $\kappa_i(P)$ even and $\lambda_i(P)$ odd residual generators. Each copy of $A_{\mathfrak m}$ or $\Pi A_{\mathfrak m}$ contributes one copy of $R_{\mathfrak m}$ to the even component, so computing the rank of $(P_{\mathfrak m})_0$ over $R_{\mathfrak m}$ yields
\[
\kappa_i(P)+\lambda_i(P)=r(P). \qedhere
\]
\end{proof}

Observe that $r(P)$ measures the rank of $P_0$ over $R$. For example, $r(A)=1$, although the underlying $R$-module of $A$ has rank two.

\subsection{The classification theorem}

\begin{proposition}\label{prop:residual_ranks_determine}
Assume that $R$ is commutative, unital, nonzero and
semilocal with connected spectrum, and that $f\in R$
is not a unit. Let $P,Q$ be projective super left
$A_f$-modules. Then $P$ and $Q$ are evenly isomorphic
if and only if
\[
\kappa_i(P)=\kappa_i(Q),
\qquad
\lambda_i(P)=\lambda_i(Q)
\]
for every connected component $C_i$ of $V(f)$.
\end{proposition}

\begin{proof}
An even isomorphism preserves the residual parity ranks,
so only the converse requires proof.

Suppose that the displayed equalities hold. Since $f$
is not a unit, $V(f)$ is nonempty. By
Lemma~\ref{lem:rank_sum}, the common residual data give
\[
r(P)=r(Q)=:r.
\]

For each maximal ideal $\mathfrak m$ of $R$, write
$k(\mathfrak m)=R/\mathfrak m$ and let
\[
D_{\mathfrak m}:=
\begin{cases}
k(\mathfrak m), \text{ concentrated in even degree},
  & f\in\mathfrak m,\\[1mm]
k(\mathfrak m)[u]/(u^2-f_{\mathfrak m}),
  & f\notin\mathfrak m,
\end{cases}
\]
where $f_{\mathfrak m}$ is the image of $f$ in
$k(\mathfrak m)$. Put
\[
P(\mathfrak m):=D_{\mathfrak m}\otimes_{A_f}P,
\qquad
Q(\mathfrak m):=D_{\mathfrak m}\otimes_{A_f}Q.
\]

If $f\in\mathfrak m$, let $C_i$ be the component
containing $\mathfrak m/(f)$. The even and odd
dimensions of $P(\mathfrak m)$ over $k(\mathfrak m)$
are $\kappa_i(P)$ and $\lambda_i(P)$, respectively.
The corresponding dimensions for $Q(\mathfrak m)$
are equal by hypothesis. Hence
\[
P(\mathfrak m)\cong Q(\mathfrak m)
\]
by an even isomorphism.

If $f\notin\mathfrak m$, then $u$ is invertible in
$D_{\mathfrak m}$, and
\[
P(\mathfrak m)=P/\mathfrak m P,
\qquad
Q(\mathfrak m)=Q/\mathfrak m Q.
\]
Their even components have dimension $r$ over
$k(\mathfrak m)$, because $P_0$ and $Q_0$ are free
$R$-modules of rank $r$. Multiplication by $u$
identifies the even and odd components of each module.
Thus a basis of the even component is a homogeneous
basis over $D_{\mathfrak m}$, and
\[
P(\mathfrak m)\cong D_{\mathfrak m}^{(r)}
\cong Q(\mathfrak m).
\]

Let $J=J_{\mathrm{gr}}(A_f)$. The residual decomposition
established in Section~\ref{sec:beyond_local} gives
\[
A_f/J\cong\prod_{\mathfrak m}D_{\mathfrak m}.
\]
This is a finite product, since $R$ is semilocal.
The even isomorphisms at its factors therefore assemble
to an even isomorphism
\[
P/JP\cong Q/JQ.
\]
Theorem~\ref{thm:isomorphism_mod_J} now yields
$P\cong Q$.
\end{proof}

For finite rank $r$, the data reduce to $(r,\lambda_1,\dots,\lambda_s)$ with $0\le\lambda_i\le r$, since $\kappa_i=r-\lambda_i$. In infinite rank one must keep both cardinals: for instance, $(\aleph_0,0)$ and $(\aleph_0,1)$ have the same sum and the same first coordinate, but they define distinct types.

\subsection{Rank-one representatives}

Let $\Omega:=\{1,\dots,s\}$. For each subset $B\subseteq\Omega$, we construct a rank-one projective $L_B$ whose residual odd generator occurs exactly in the components indexed by $B$.

Define
\[
\varepsilon_B:=\sum_{i\notin B} e_i\in S.
\]
Choose $a\in R$ lifting $\varepsilon_B$. Since $\varepsilon_B$ is idempotent in $S=R/(f)$, there exists $b\in R$ such that
\[
a-a^2=fb.
\]
Consider the even endomorphism of $A\oplus\Pi A$ given by
\[
T_B(x,z):=\bigl(ax+uz,\; bux+(1-a)z\bigr).
\]
Then $T_B^2=T_B$: indeed, using $u^2=f$ and the commutativity of $R$ with $u$, one computes
\[
T_B^2(x,z)=\bigl((a^2+fb)x+uz,\; bux+(f b+(1-a)^2)z\bigr)=T_B(x,z),
\]
because $a^2+fb=a$ and $fb+(1-a)^2=1-a$.

Set
\[
L_B:=\operatorname{Im}(T_B)\subseteq A\oplus\Pi A.
\]
Since $T_B$ is an even idempotent endomorphism of the projective module $A\oplus\Pi A$, the image $L_B$ is finitely generated and projective. Reducing the splitting modulo $u$ gives
\[
L_B/uL_B\cong S\varepsilon_B\oplus\Pi\bigl(S(1-\varepsilon_B)\bigr).
\]
In the component $C_i$, the residual parity pair is $(0,1)$ if $i\in B$ and $(1,0)$ if $i\notin B$. By Lemma~\ref{lem:rank_sum}, $r(L_B)=1$. By Proposition~\ref{prop:residual_ranks_determine},
the even isomorphism class of $L_B$ is independent
of the choices of $a$ and $b$, since its residual
parity ranks depend only on $B$.
\[
L_\varnothing\cong A,\qquad L_\Omega\cong\Pi A,\qquad
\Pi L_B\cong L_{\Omega\setminus B}.
\]
The decisive step is the construction of an even idempotent in the endomorphism ring of $A\oplus\Pi A$. When $R$ is connected and $B$ is proper and nonempty, the idempotent $\varepsilon_B$ cannot lift to an idempotent of $R$.

\begin{proposition}\label{prop:realization}
Let $R$ be a nonzero commutative semilocal ring
with connected spectrum, let $f\in R$ be
non-invertible, and put
\[
A=A_f=R[u]/(u^2-f),\qquad |u|=1.
\]
Let $C_1,\dots,C_s$ be the connected components
of $V(f)$, and write $\Omega=\{1,\dots,s\}$.

Let $r$ be a cardinal, and suppose that cardinals
$\kappa_i,\lambda_i$ satisfy
\[
\kappa_i+\lambda_i=r
\qquad (i\in\Omega).
\]
Then there exists a projective super left
$A$-module $P$ such that
\[
r(P)=r,\qquad
\kappa_i(P)=\kappa_i,\qquad
\lambda_i(P)=\lambda_i
\qquad (i\in\Omega).
\]
Moreover, $P$ can be chosen as a direct sum of
$r$ rank-one projectives of the form $L_B$.

If $r$ is finite, one may take
\[
P=\bigoplus_{j=1}^{r}L_{B_j},
\qquad
B_j=\{i\in\Omega\mid \lambda_i\ge j\}.
\]
For $r=0$, this is the empty direct sum,
namely the zero module.
\end{proposition}

\begin{proof}
Choose a set $T$ of cardinality $r$.
For each $i\in\Omega$, the equality
$\kappa_i+\lambda_i=r$ allows us to choose
a partition
\[
T=E_i\sqcup O_i,
\qquad
|E_i|=\kappa_i,\qquad |O_i|=\lambda_i.
\]
For each $t\in T$, define
\[
B(t)=\{i\in\Omega\mid t\in O_i\}.
\]
Set
\[
P=\bigoplus_{t\in T}L_{B(t)}.
\]
Each $L_{B(t)}$ is projective, so $P$ is
projective. Since the even component of each
$L_{B(t)}$ is free of rank one over $R$,
\[
P_0\cong\bigoplus_{t\in T}R=R^{(T)}.
\]
Thus $r(P)=r$.

Reduction modulo $u$ commutes with direct sums:
\[
P/uP\cong
\bigoplus_{t\in T}
\bigl(L_{B(t)}/uL_{B(t)}\bigr).
\]
On the component $C_i$, the summand indexed
by $t$ contributes one odd residual generator
if $i\in B(t)$, and one even residual generator
otherwise. By the definition of $B(t)$,
these alternatives are equivalent to
$t\in O_i$ and $t\in E_i$, respectively.
Consequently,
\[
\kappa_i(P)=|E_i|=\kappa_i,
\qquad
\lambda_i(P)=|O_i|=\lambda_i.
\]

If $r$ is finite, take $T=\{1,\dots,r\}$ and
\[
O_i=\{1,\dots,\lambda_i\},
\qquad
E_i=T\setminus O_i.
\]
Then $|E_i|=r-\lambda_i=\kappa_i$, and
\[
B(j)=\{i\in\Omega\mid j\le\lambda_i\}=B_j.
\]
This gives the stated finite-rank formula.
The case $r=0$ follows by taking $T=\varnothing$.
\end{proof}

\begin{theorem}\label{thm:classification_quadratic}
Assume that $R$ is commutative, unital, nonzero and
semilocal with connected spectrum, and let $f\in R$
be non-invertible. Let $C_1,\dots,C_s$ be the connected
components of $V(f)$.

For each cardinal $r$, the even isomorphism classes
of projective super left $A_f$-modules $P$ with
$r(P)=r$ are in bijection with the families of cardinals
\[
\bigl((\kappa_1,\lambda_1),\dots,
      (\kappa_s,\lambda_s)\bigr)
\]
satisfying
\[
\kappa_i+\lambda_i=r
\qquad\text{for every }i.
\]
The bijection assigns to $P$ its residual parity ranks.
Direct sums add these ranks coordinatewise, and the
parity shift $\Pi$ exchanges $\kappa_i$ and $\lambda_i$
in every component.
\end{theorem}

\begin{proof}
Lemma~\ref{lem:rank_sum} shows that the residual ranks
of every projective supermodule satisfy the required
equalities. Proposition~\ref{prop:residual_ranks_determine}
shows that these ranks determine its even isomorphism
class. Proposition~\ref{prop:realization} shows that every
admissible family is realized.

Reduction modulo $u$ and passage to the homogeneous
components commute with direct sums, so the ranks
add coordinatewise. The parity shift exchanges the
two homogeneous components and hence exchanges the
residual even and odd ranks.
\end{proof}

\begin{corollary}\label{cor:indecomposables}
There are exactly $2^s$ even isomorphism classes of nonzero graded indecomposable projective super left $A_f$-modules, namely the classes of $L_B$ for $B\subseteq\Omega$.
\end{corollary}

\begin{proof}
A projective module of rank zero is zero by Theorem~\ref{thm:classification_quadratic}, and the rank is additive. A module of rank one cannot decompose as a direct sum of two nonzero summands, since each nonzero summand has positive rank. Every module of rank $r>1$ decomposes by Proposition~\ref{prop:realization} as a direct sum of rank-one modules $L_{B(t)}$. This also excludes indecomposables of infinite rank.
\end{proof}

\begin{corollary}\label{cor:superfree_criterion}
A graded projective super left $A_f$-module $P$ is superfree if and only if the pair $(\kappa_i(P),\lambda_i(P))$ is constant in $i$.
\end{corollary}

\begin{proof}
If $P$ is superfree, reducing a global homogeneous basis modulo $u$ shows that the parity counts are the same in every component. Conversely, if $(\kappa_i,\lambda_i)=(\kappa,\lambda)$ for all $i$, compare $P$ with $A_f^{(\kappa)}\oplus(\Pi A_f)^{(\lambda)}$; both have the same residual parity ranks in every component, so Theorem~\ref{thm:classification_quadratic} gives an isomorphism. This recovers the criterion of Section~\ref{sec:beyond_local}.
\end{proof}

\begin{corollary}\label{cor:counting}
For finite rank $r$, there are $(r+1)^s$ even isomorphism classes of projective super left $A_f$-modules of rank $r$, of which $r+1$ are superfree. The number of classes without a homogeneous basis is
\[
(r+1)^s-(r+1).
\]
\end{corollary}

\begin{proof}
Each $\lambda_i$ can be chosen independently in $\{0,1,\dots,r\}$. The superfree classes correspond to a constant tuple $(\lambda,\dots,\lambda)$, giving $r+1$ possibilities.
\end{proof}

\begin{corollary}\label{cor:parity_change}
For every graded projective $P$ of rank $r$, finite or infinite,
\[
P\oplus\Pi P\cong A_f^{(r)}\oplus(\Pi A_f)^{(r)}.
\]
However, if $P$ is finitely generated and not superfree, adding a finitely generated superfree module does not make it superfree.
\end{corollary}

\begin{proof}
In each component $C_i$, the parity ranks of $P\oplus\Pi P$ are
\[
(\kappa_i+\lambda_i,\;\lambda_i+\kappa_i)=(r,r),
\]
which is constant in $i$; Corollary~\ref{cor:superfree_criterion} gives the isomorphism. For the second assertion, adding a superfree module of type $(a,b)$ adds the same pair $(a,b)$ to every component, so the differences $\lambda_i-\lambda_j$ remain unchanged.
\end{proof}

\subsection{Classification versus uniqueness of decomposition}

For $B,C\subseteq\Omega$, one has
\[
L_B\oplus L_C\cong L_{B\cap C}\oplus L_{B\cup C}.
\]
Indeed, in each component $i$, the number of odd residual generators is the same on both sides:
\[
\mathbf 1_{i\in B}+\mathbf 1_{i\in C}
=
\mathbf 1_{i\in B\cap C}+\mathbf 1_{i\in B\cup C}.
\]
If $B$ and $C$ are incomparable, the two pairs of indecomposable classes are different. Hence, for $s\ge 2$, uniqueness of decomposition into indecomposables fails, even for finitely generated projectives. Cancellation between finite direct sums does hold, because the classification data add in $\mathbb N_0^{\,s+1}$ (namely $r,\lambda_1,\dots,\lambda_s$).

\begin{proposition}\label{prop:rank_one_relations}
The relations $L_B\oplus L_C\cong L_{B\cap C}\oplus L_{B\cup C}$ generate all additive relations among the classes of rank-one projectives in the monoid of finitely generated projective supermodules.
\end{proposition}

\begin{proof}
A finitely generated projective of rank $r$ decomposes by Proposition~\ref{prop:realization} as a sum of $r$ rank-one classes $L_{B_j}$. Replacing an incomparable pair $(B,C)$ by $(B\cap C,B\cup C)$ increases the sum of squares $\sum_j |B_j|^2$ by
\[
2\,|B\setminus C|\cdot |C\setminus B|>0,
\]
and this sum is bounded by $r s^2$. Thus the process terminates in a chain. Ordered by decreasing inclusion, that chain is determined by the numbers $\lambda_i$ through the formula $B_j=\{i\mid \lambda_i\ge j\}$ of Proposition~\ref{prop:realization}. Hence every expression reduces to the same chain for a given class. These intersection-and-union relations have a combinatorial antecedent in the theory of distributive lattices; see \cite{hibi1987distributive}.
\end{proof}

\begin{example}\label{ex:two_components_classification}
We return to the negative example of Section~\ref{sec:beyond_local}: $R$ is the localization of $K[t,y]$ away from $\mathfrak m_0=(t,y)\cup\mathfrak m_1=(t-1,y)$, and $f=t(t-1)$. Then
\[
S\cong R/(t)\times R/(t-1)
\]
has two local factors. Number the component $t=0$ first and the component $t=1$ second. The four indecomposable classes and their odd residual ranks $(\lambda_1,\lambda_2)$ are
\[
\begin{array}{c|c}
\text{module} & (\lambda_1,\lambda_2)\\ \hline
A & (0,0)\\
L_{\{1\}} & (1,0)\\
L_{\{2\}} & (0,1)\\
\Pi A & (1,1).
\end{array}
\]
The idempotent of Section~\ref{sec:beyond_local} with $a=t$ and $b=-1$ produces $L_{\{1\}}$, and its parity shift produces $L_{\{2\}}$. We have
\[
L_{\{1\}}\oplus L_{\{2\}}\cong A\oplus\Pi A.
\]
In rank two there are nine classes of projectives, three superfree and six not superfree. The displayed equality gives two decompositions of the same class.
\end{example}

\subsection{Units, $f=0$, and disconnected spectra}

If $f$ is a unit in $R$, then $V(f)=\varnothing$, and $P/uP=0$ for every projective $P$, because $u$ is invertible in $A_f$. In this case one must retain $r(P)$. Multiplication by $u$ identifies the even and odd parts of $P$, and choosing an $R$-basis of $P_0$ via Hinohara's theorem \cite{hinohara1962projective,hinohara1963weakly} yields
\[
P\cong A_f^{(r)}.
\]
There is a unique indecomposable class up to even isomorphism, and $A_f\cong\Pi A_f$.

If $f=0$, then $S=R$ and, under the connectedness hypothesis on $\operatorname{Spec}(R)$, we have $s=1$. The classification is by a single pair $(\kappa,\lambda)$ with $\kappa+\lambda=r$. Notice that no division by $f$ occurs in the construction of the idempotent.

If $\operatorname{Spec}(R)$ is disconnected, decompose $R$ into its finitely many connected factors and apply the theorem to each factor. An indecomposable projective has support in a single factor. If $s_j$ is the number of connected components of $V(f)$ in the $j$-th factor, then the total number of indecomposable classes is
\[
\sum_j 2^{s_j},
\]
with the convention $2^0=1$ when $f$ is a unit in that factor. For a projective to be globally superfree, there must be a single pair $(\kappa,\lambda)$ compatible with all factors; in factors where $f$ is a unit, only the total rank $\kappa+\lambda$ is required.

The comparison of projective modules via their residual reductions is based on \cite{prihoda2007projective}, and the freeness of projective modules over commutative semilocal rings with connected spectrum is due to \cite{hinohara1962projective,hinohara1963weakly}. The description of monoids of projectives by equations among multiplicities has antecedents in \cite{herbera2009big}; the Noetherian and countably generated framework of that paper differs from the hypotheses used here. The combinatorial relations of Proposition~\ref{prop:rank_one_relations} go back to distributive lattice theory \cite{hibi1987distributive}. A preliminary literature review does not establish bibliographic priority for the full realization of arbitrary cardinal rank data by the modules $L_B$ in this quadratic family.


\bibliography{biblio}
\bibliographystyle{amsplain}

\end{document}